\def\FINAL{}

\documentclass[11pt]{amsart}

\newif\ifworkingcopy
\ifdefined\FINAL \workingcopyfalse \else \workingcopytrue \fi

\newcommand{\workingnotesfile}{Harmonic Berezin - general case - working notes V4}

\usepackage[utf8]{inputenc}
\usepackage[T1]{fontenc}
\usepackage{lmodern}% scalable fonts (Type 1) with T1 encoding
\usepackage{microtype}
\usepackage{amsmath,amssymb,amsthm}
\usepackage{mathtools}
\usepackage{xcolor}
\usepackage{booktabs}
\usepackage{graphicx}
\ifworkingcopy
  \usepackage[paperwidth=260mm,paperheight=279.4mm,left=27mm,textwidth=161.9mm,
              top=27mm,bottom=27mm,marginparsep=5mm,marginparwidth=40mm,
              asymmetric]{geometry}% pointers always in the right margin
  \usepackage{xr-hyper}% must be loaded before hyperref
\else
  \usepackage[letterpaper,margin=27mm]{geometry}
\fi
\usepackage[colorlinks=true,linkcolor=blue,citecolor=blue,urlcolor=blue]{hyperref}
\ifworkingcopy
\fi

\newtheorem{theorem}{Theorem}[section]
\newtheorem{proposition}[theorem]{Proposition}
\newtheorem{lemma}[theorem]{Lemma}

\newtheorem{mainthm}{Theorem}% main results: Theorems A, B, C, ...

\theoremstyle{definition}

\theoremstyle{remark}
\newtheorem{remark}[theorem]{Remark}
\newtheorem{example}[theorem]{Example}

\newcommand{\R}{\mathbb{R}}
\newcommand{\C}{\mathbb{C}}
\newcommand{\N}{\mathbb{N}}
\newcommand{\Hn}{\mathbb{H}^n}

\newcommand{\rt}{\tilde\rho}
\newcommand{\bharm}{b^{\mathrm{harm}}}

\newcommand{\Bharm}{B_\alpha}

\newcommand{\dd}{\,\mathrm{d}}

\newcommand{\WN}[1]{\ifworkingcopy\marginpar{\raggedright\footnotesize\color{red}%
  \hypersetup{linkcolor=red,filecolor=red,citecolor=red,urlcolor=red}#1}\fi}

\title[Harmonic Berezin transform on the half-space]{Full asymptotic expansion of the harmonic Berezin transform on the half-space with vertical weights}
\author{Jaroslav Brad\'{\i}k}
\address{Mathematical Institute, Silesian University in Opava, Na Rybn\'i\v{c}ku 1, 74601, Opava, Czech Republic}
\email{jaroslav.bradik@math.slu.cz}
\thanks{Research supported by GA\v{C}R grant no.~25-18042S}
\ifworkingcopy
  \date{\textcolor{red}{Working copy, \today}}
\fi

\begin{document}

\begin{abstract}
We study the harmonic Berezin transform on the upper half-space $\Hn$ with vertical weights $\rho(y)^\alpha$, as
$\alpha\to\infty$. For bounded symbols that are smooth near a point, we prove a full asymptotic expansion in negative
powers of $\alpha$, whose coefficients are differential operators determined by a finite procedure from the
derivatives of $\log\rho$ at the height of the point. Besides being positive, continuous and non-decreasing, the
weight need only be log-concave, and smooth with $(\log\rho)''<0$ near the point; global log-concavity can be replaced by a condition on the tangent line of
$\log\rho$ at the point, which is the natural condition for Laplace's method. The leading coefficient is the
identity, and we give the next two in closed form. For symbols depending only on the vertical variable, the second of
these corrects a formula in an earlier paper of the author.
For the kernel on the diagonal we give a direct proof of the full expansion, with its first two corrections, and we show
that in dimension two all coefficients beyond the leading one annihilate harmonic functions. The proofs work directly on
the half-space: a Fourier transform in the horizontal variable reduces the problem to real Laplace integrals,
without explicit kernels and without the Siegel domain.
\end{abstract}

\maketitle

% ===============================================================
% Sections, following claude/Article plan.md. Each section starts with a margin pointer (working copy only)
% to its sources in the working notes; \TBD marks what is still to be written.
% ===============================================================

\section{Introduction}\label{sec:intro}

The Berezin transform of a bounded function $f$ on a domain with a weight is the integral of $f$ against the
normalized squared modulus of the reproducing kernel of the corresponding weighted Bergman space; for the harmonic
spaces studied here, see \eqref{eq:Berezin} below. Its asymptotic behaviour,
as the power $\alpha$ of the weight tends to infinity, is a basic question in Berezin quantization. For spaces of
holomorphic functions it is well understood: Engli\v{s} \cite{Englis2002} obtained full asymptotic expansions of
weighted Bergman kernels and of the Berezin transform for a large class of weights on bounded pseudoconvex domains, with
differential operators as coefficients.

\WN{Sect.~\ref{WN-sec:known}}%
For spaces of harmonic functions much less is known, since the holomorphic tools are not available. The full
expansion of the harmonic Berezin transform has been obtained on the real unit ball with the weights
$(1-|x|^2)^\alpha$ by Blaschke \cite{Blaschke2014} and on the harmonic Fock space with Gaussian weights, in even
real dimension, by Engli\v{s} \cite{Englis2010Fock}, in both cases at points other than the centre, where the
expansion takes a different form; and on the upper half-space with the weights $y^\alpha$ by Jahn
\cite{Jahn2013}. In each case the first correction to the identity is explicit, and the reproducing kernel is given by an
explicit formula, from which the asymptotics is derived.

For general vertical weights $\rho(y)^\alpha$ on the upper half-space $\Hn$ the kernel is no longer explicit.
Engli\v{s} \cite{Englis2016} expressed it as a Fourier integral, formula \eqref{eq:kernel} below. Following
\cite{Bradik2025}, we call a weight $\rho$ \emph{suitable} if $\rho\in C^\infty[0,\infty)$ is positive on $(0,\infty)$,
$\rho(0)=0<\rho'(0)$, $\int_0^\infty e^{ty}\rho(y)\dd y=+\infty$ for every $t>0$, and $\rho'>0$ and $(\rho'/\rho)'<0$ on
$(0,\infty)$; these are the hypotheses of \cite[Thm.~3]{Englis2016}, where the growth condition alone is called
admissibility. For suitable weights, Engli\v{s} obtained the leading term of the kernel on the diagonal by relating
it to the Bergman kernel of the Siegel domain $\{(z,w)\in\C^{n-2}\times\C:\operatorname{Im}w>|z|^2\}$ with
the weight $\rho(\operatorname{Im}w-|z|^2)^\alpha$ \cite[Thm.~3]{Englis2016}, and noted that the full expansion follows
in the same way \cite[Sect.~5.1]{Englis2016}. Using the same Siegel domain
together with \cite{Englis2002}, the author obtained the expansions of the kernel near the diagonal and of
the Berezin transform for vertical symbols $f(x,y)=g(y)$ \cite{Bradik2025}. The kernel takes different forms there for
$n=2$ and for $n\ge3$; Remark~\ref{rem:holo} explains why, and shows that for $n=2$ the harmonic Berezin transform has
the same expansion as the holomorphic one on the upper half-plane in $\C$, with the same weight.

In this paper we obtain the full asymptotic expansion of the harmonic Berezin transform on $\Hn$ for general
vertical weights and general bounded symbols that are smooth near the point. The coefficients are differential operators
$Q_j=\sum_{2k+m\le2j}c_{jkm}(b)\,\Delta_x^k\partial_y^m$, where $\Delta_x$ is the Laplacian in $x$, computed by a finite
procedure from the derivatives of $\log\rho$ at the height $b$ of the point. Throughout, $\rho$ is positive, continuous
and non-decreasing on $(0,\infty)$. Our main results are:
\begin{itemize}
  \item \emph{The full expansion} (Theorem~\ref{thm:A}) requires only that $\rho$ be log-concave, and smooth with
        $(\log\rho)''<0$ near $b$. Apart from the suitable weights, this covers weights that do not vanish at $0$ and weights
        that are smooth only near $b$.
  \item \emph{Beyond log-concavity}, Theorem~\ref{thm:B} replaces global log-concavity by a condition on the tangent
        line of $\log\rho$ at $b$, which is the natural condition for Laplace's method. For example, it applies to
        $\rho=1+y^2$ at every $b>u_2$, where $u_2\approx1.98$ is the point at which the tangent line of $\log\rho$ passes
        through the origin (Example~\ref{ex:1y2} and Figure~\ref{fig:tangent}).
  \item \emph{The operators $Q_1$ and $Q_2$} are given explicitly (Theorem~\ref{thm:C}). For $\rho=y$, $Q_1$ is
        the operator found in \cite[Thm.~1]{Jahn2013}, and $Q_2$ is new as far as we know.
  \item \emph{The kernel on the diagonal} (Theorem~\ref{thm:D}) has a full expansion under the same weak
        hypotheses. We prove it by a different method from \cite{Englis2016}, directly on $\Hn$, and compute the first two
        corrections to the leading term.
  \item \emph{In dimension two} (Theorem~\ref{thm:E}) every $Q_j$ with $j\ge1$ annihilates harmonic functions, whereas for
        $n\ge3$ already $Q_1$ does not. As often in the theory of harmonic functions, the plane is special.
\end{itemize}

\WN{Rem.~\ref{WN-rem:frequency} (method)}%
The method works on $\Hn$ throughout, without explicit kernels. The Fourier transform in the horizontal variable
diagonalizes the problem: the weight enters only through the Laplace transform $\rt_\alpha$ of $\rho^\alpha$, the
horizontal oscillation of a symbol becomes a shift in frequency (Proposition~\ref{prop:plane}), and the horizontal
moments of the Berezin measure become frequency derivatives of a positive multiplier (Section~\ref{sec:proofA}).
Rotation invariance and Pizzetti's formula reduce general symbols to these moments. Everything then reduces to
real Laplace integrals, in the vertical variable and the frequency, with a non-degenerate maximum. In contrast to
\cite{Jahn2013}, no complex phase appears, and in contrast to \cite{Englis2016} and \cite{Bradik2025}, no Siegel
domain is needed.

\WN{Sect.~\ref{WN-sec:Bra25Q2}, \ref{WN-sec:Bra25hyp}}%
For vertical symbols, Theorems~\ref{thm:A} and~\ref{thm:C} recover the existence of the expansion of
\cite[Thm.~2]{Bradik2025} and its operator $Q_1$, with a self-contained proof and under weaker hypotheses,
and they correct its operator $Q_2$. The one printed there was taken from
\cite[Thm.~11]{Englis2002}, a formula for special weights that carry an extra determinant factor; on the Siegel
domain they differ from the weights $\rho(\operatorname{Im}w-|z|^2)^\alpha$ used in \cite{Bradik2025}
(Remark~\ref{rem:Q2Bra}, where an exact example for $\rho=y$ confirms the correction). Moreover, the proof in \cite{Bradik2025} applies \cite[Thm.~2]{Englis2002} on
the Siegel domain. That theorem requires an auxiliary domain to be smoothly bounded; this fails here, because the
Siegel domain is unbounded, so the theorem does not apply directly. The proof given here works on $\Hn$ and does not need it.

Section~\ref{sec:results} fixes the setting and states the main results. Section~\ref{sec:prelim} collects the
preliminaries: the ratio formula for vertical symbols, the expansion of the inner Laplace integral, and the
localization at the dominant frequency. Theorems~\ref{thm:D}, \ref{thm:A}, \ref{thm:C}, \ref{thm:B}
and~\ref{thm:E} are proved in Sections~\ref{sec:diagonal}--\ref{sec:dim2}, in this order; the proof of
Theorem~\ref{thm:D} is also used in Section~\ref{sec:proofA}, for the normalization of the Berezin measure.

\section{Setting and main results}\label{sec:results}

\subsection{Setting}\label{ssec:setting}
Let $n\ge2$ and $\Hn=\{(x,y)\in\R^{n-1}\times\R:\ y>0\}$. Throughout, the weight
$\rho\colon(0,\infty)\to(0,\infty)$ is continuous and non-decreasing, and $\alpha>0$ is a real parameter.
We put
\[
  \ell:=\log\rho,\qquad
  \rt_\alpha(t):=\int_0^\infty\rho(y)^\alpha e^{-2ty}\dd y\in(0,+\infty]\qquad(t>0),
\]
with the convention\WN{Sect.~\ref{WN-sec:setting}; Rem.~\ref{WN-rem:kernel}} $1/\rt_\alpha(t)=0$ if $\rt_\alpha(t)=+\infty$, and, when $\ell$ is $k$ times
differentiable at the point $b$ under consideration, $\ell_k:=\ell^{(k)}(b)$.

The weighted harmonic Bergman space $\bharm(\Hn,\rho^\alpha)$ consists of the harmonic functions $h$ on
$\Hn$ with $\|h\|^2=\int_{\Hn}|h(x,y)|^2\rho(y)^\alpha\dd x\dd y<\infty$, with the corresponding inner
product. Since $\rho$ is positive and continuous, the mean value property makes
point evaluations bounded and the space closed in $L^2$, so it is a reproducing kernel Hilbert space. Its
reproducing kernel, the harmonic Bergman kernel, is
\begin{equation}\label{eq:kernel}
  R_\alpha(x,y;a,b)=(2\pi)^{1-n}\int_{\R^{n-1}}
  \frac{e^{i(x-a)\cdot\xi-(b+y)|\xi|}}{\rt_\alpha(|\xi|)}\dd\xi .
\end{equation}
This formula, and its diagonal value \eqref{eq:diagonal} below, are due to Engli\v{s}
\cite[(24)--(26)]{Englis2016}, with $\rho$ replaced by $\rho^\alpha$; see also \cite[Lemma~2]{Bradik2025}. We sketch
the argument, which uses only the standing assumptions.

Let $h$ belong to the space. On each
strip $c<y<c'$ the weight is bounded below, so the Fourier transform $\hat h(\xi,y)$ of $h(\cdot,y)$ is defined for
almost every $y$, and harmonicity gives $\partial_y^2\hat h=|\xi|^2\hat h$ in the sense of distributions; hence
$\hat h(\xi,y)=A(\xi)e^{-y|\xi|}+B(\xi)e^{y|\xi|}$ for almost every $\xi\ne0$. Since $\rho$ is non-decreasing,
$\int_0^\infty\rho(y)^\alpha e^{2y|\xi|}\dd y=\infty$, so $B=0$ almost everywhere, and Plancherel's theorem gives
$\|h\|^2=(2\pi)^{1-n}\int|A(\xi)|^2\rt_\alpha(|\xi|)\dd\xi$; in particular $A=0$ almost everywhere where
$\rt_\alpha=\infty$.

Conversely, every such $A$ with finite integral defines an element of the space, namely
$h(x,y)=(2\pi)^{1-n}\int_{\R^{n-1}}A(\xi)e^{ix\cdot\xi-y|\xi|}\dd\xi$; by the Cauchy--Schwarz inequality and
Lemma~\ref{lem:rtbound} the integral converges absolutely, also after differentiation in $(x,y)$, locally
uniformly in $y>0$, so $h$ is harmonic. By the same lemma, $\xi\mapsto e^{-ia\cdot\xi-b|\xi|}/\rt_\alpha(|\xi|)$ (with $1/\infty=0$)
has finite weighted norm; it represents the evaluation at $(a,b)$, which gives \eqref{eq:kernel}.

As in every harmonic Bergman space, the kernel $R_\alpha$ is real-valued and symmetric, because the space is closed under
complex conjugation; in \eqref{eq:kernel} this corresponds to the multiplier being real and even. By \eqref{eq:kernel},
its value on the diagonal does not depend on $a$:
\begin{equation}\label{eq:diagonal}
  R_\alpha(b,b):=R_\alpha(a,b;a,b)=(2\pi)^{1-n}\,|S^{n-2}|\int_0^\infty\frac{r^{n-2}e^{-2br}}{\rt_\alpha(r)}\dd r,
\end{equation}
where $|S^{n-2}|=2\pi^{(n-1)/2}/\Gamma(\frac{n-1}2)$ is the area of the unit sphere in $\R^{n-1}$
(so $|S^0|=2$). Thus $R_\alpha(b,b)>0$ if and only if $\rt_\alpha(t)<\infty$ for some $t>0$, that is, if
and only if $\rho$ grows at most exponentially: if $\rt_\alpha(t)<\infty$ then, $\rho$ being non-decreasing,
$\rho(y)^\alpha e^{-2t(y+1)}\le\int_y^{y+1}\rho(u)^\alpha e^{-2tu}\dd u\le\rt_\alpha(t)$ for every $y>0$. This holds under each set of hypotheses below, and we
assume it whenever the Berezin transform appears.

The harmonic Berezin transform of $f\in L^\infty(\Hn)$ is
\begin{equation}\label{eq:Berezin}
  \Bharm f(a,b):=\int_{\Hn}f\dd W_{a,b},\qquad
  \dd W_{a,b}(x,y):=\frac{R_\alpha(x,y;a,b)^2\,\rho(y)^\alpha}{R_\alpha(b,b)}\dd x\dd y .
\end{equation}
By the reproducing property, $W_{a,b}$ is a probability measure on $\Hn$, the \emph{Berezin measure} at
$(a,b)$. In particular $\Bharm1=1$ and $|\Bharm f|\le\|f\|_\infty$.

For a function $F(\alpha)$ and numbers $c_j$ we write $F(\alpha)\approx\sum_{j\ge0}c_j\alpha^{-j}$ if
$F(\alpha)-\sum_{j=0}^{N-1}c_j\alpha^{-j}=O(\alpha^{-N})$ as $\alpha\to\infty$ for every $N\ge1$, and
$F\approx G\sum_jc_j\alpha^{-j}$ if $F/G\approx\sum_jc_j\alpha^{-j}$.

\subsection{The full asymptotic expansion}\label{ssec:expansion}
\WN{Sect.~\ref{WN-sec:hyp}; Cor.~\ref{WN-cor:full}; Sect.~\ref{WN-sec:Rjconstraints}(a)}%
For a point $b>0$ we use the hypotheses
\begin{itemize}
  \item[(H1)] $\rho$ is log-concave on $(0,\infty)$, that is, $\ell$ is concave;
  \item[(H2)] $\rho$ is $C^\infty$ in a neighbourhood of $b$, and $\ell''(b)<0$.
\end{itemize}
(H1) is global and requires no differentiability; (H2) is a condition at $b$ only. Under (H1)--(H2),
$\ell'(b)>0$: $\ell'$ is non-negative, since $\rho$ is non-decreasing, and strictly decreasing near $b$.

\begin{mainthm}\label{thm:A}
Let $\rho$ satisfy {\rm(H1)}, and {\rm(H2)} at $b>0$, and let $a\in\R^{n-1}$. There are differential
operators
\begin{equation}\label{eq:Rj}
  Q_j=\sum_{2k+m\le2j}c_{jkm}(b)\,\Delta_x^k\partial_y^m\quad(j\ge0),\qquad Q_0=I,\qquad c_{j00}=0\ \ (j\ge1),
\end{equation}
where $\Delta_x$ is the Laplacian in $x\in\R^{n-1}$, such that for every integer $N\ge0$ and every
$f\in L^\infty(\Hn)$ of class $C^{2N+2}$ near $(a,b)$
\[
  \Bharm f(a,b)=\sum_{j=0}^N\frac{Q_jf(a,b)}{\alpha^j}+O(\alpha^{-N-1})\qquad(\alpha\to\infty),
\]
where $Q_jf(a,b):=\sum_{k,m}c_{jkm}(b)\,(\Delta_x^k\partial_y^mf)(a,b)$. In particular $\Bharm f(a,b)\approx\sum_{j\ge0}Q_jf(a,b)\,\alpha^{-j}$ if $f$ is $C^\infty$ near $(a,b)$.
The coefficients are $c_{jkm}(b)=F_{jkm}\big(\ell'(b),\ell''(b),\dots,\ell^{(M_j)}(b)\big)$, where $M_j$ and
the functions $F_{jkm}$ depend only on $n$, $j$, $k$ and $m$; they are computed by a finite procedure
(Section~\ref{sec:proofA}).
\end{mainthm}

\begin{remark}\label{rem:notneeded}
\WN{Sect.~\ref{WN-sec:hyp} (comparison with suitability); Sect.~\ref{WN-sec:recovered}; Sect.~\ref{WN-sec:ex-y}, \ref{WN-sec:expexample}, \ref{WN-sec:ex-shift}, \ref{WN-sec:ex-min}}%
Smoothness of $\rho$ is needed only near $b$, and strict concavity of $\ell$ only at $b$.
Theorem~\ref{thm:A} needs no boundedness of $\rho$, no vanishing at $0$, and no growth condition, since a
log-concave weight grows at most exponentially. For example, it applies at every $b>0$ to $\rho=1-e^{-y}$
(bounded), to $\rho=y$ (unbounded) and to $\rho=1+y$ (with $\rho(0^+)>0$), and at every $b<1$ to
$\rho=\min(y,1)$ (not smooth at $1$).

The suitable weights of Section~\ref{sec:intro}, which are those of \cite[Thm.~3]{Englis2016} and
\cite{Bradik2025}, satisfy (H1), and (H2) at every $b>0$, so Theorem~\ref{thm:A} applies to them at
every point of $\Hn$. For vertical symbols $f(x,y)=g(y)$ only the terms with $k=0$ remain, so
Theorem~\ref{thm:A} recovers the existence of the expansion of \cite[Thm.~2]{Bradik2025}, under weaker
hypotheses; for the operators see Remark~\ref{rem:Cknown}.
\end{remark}

Global log-concavity can be replaced by conditions at the point $b$.

\begin{mainthm}\label{thm:B}
\WN{Thm.~\ref{WN-thm:strict}}%
Let $b>0$ and assume
\begin{itemize}
  \item[(A1)] $\ell$ is $C^\infty$ near $b$, and $\ell''(b)<0$;
  \item[(A2)] the function $\psi_b(y):=\ell(y)-\ell'(b)\,y$ has a strict global maximum on $(0,\infty)$ at
        $y=b$, and $\psi_b(0^+)<\psi_b(b)$;
  \item[(A3)] $\rho(y)=O(e^{\lambda y})$ as $y\to\infty$ for some $\lambda<\ell'(b)$.
\end{itemize}
Then for every $a\in\R^{n-1}$ the conclusion of Theorem~\ref{thm:A} holds at $(a,b)$, with the same
operators $Q_j$, that is, with $c_{jkm}(b)=F_{jkm}\big(\ell'(b),\dots,\ell^{(M_j)}(b)\big)$.
\end{mainthm}
The limit $\psi_b(0^+)=\ell(0^+)\in[-\infty,\infty)$ exists because $\ell$ is non-decreasing.

\begin{figure}[!b]
\centering
\includegraphics[width=\linewidth]{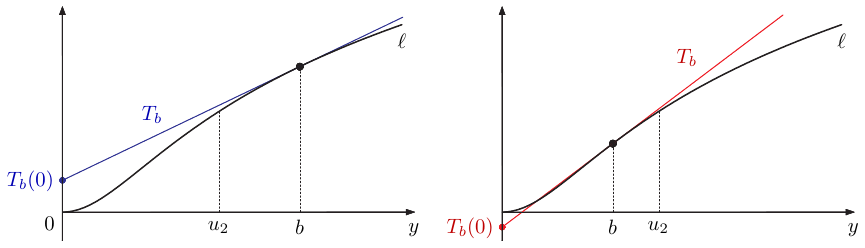}
\caption{The tangent line $T_b$ of $\ell=\log\rho$ at $b$, for $\rho=1+y^2$. Left: for $b>u_2$ it lies above $\ell$ away from $b$,
also at $0$, and Theorem~\ref{thm:B} applies. Right: for $1<b<u_2$ we have $T_b(0)<\ell(0^+)=0$, and {\rm(A2)} fails.}
\label{fig:tangent}
\end{figure}

\begin{remark}\label{rem:A123}
\WN{Thm.~\ref{WN-thm:strict} (words after it); Rem.~\ref{WN-rem:strictH}}%
Conditions (A1)--(A3) are those of Laplace's method for the integral
$\rt_\alpha(\alpha s)=\int_0^\infty e^{\alpha(\ell(y)-2sy)}\dd y$ at the rescaled frequency $s=|\xi|/\alpha=\ell'(b)/2$,
with $\xi$ as in \eqref{eq:kernel}, which dominates the Berezin measure at $(a,b)$ (Section~\ref{sec:prelim}). At this frequency the phase is
$\psi_b$; it has a single non-degenerate maximum, at $b$, which is not approached at the endpoint $0$, and
by (A3) it tends to $-\infty$ at least linearly at infinity. Geometrically (Figure~\ref{fig:tangent}), with
$T_u(y):=\ell(u)+\ell'(u)(y-u)$ the tangent line of $\ell$ at $u$, the line $T_b$ lies strictly above $\ell$ on $(0,\infty)\setminus\{b\}$, stays above it by
a positive amount as $y\to0^+$, and $\limsup_{y\to\infty}\ell(y)/y<\ell'(b)$, the slope of $T_b$.

Under (H1)--(H2), concavity gives (A1)--(A3) (Remark~\ref{rem:HimpliesA}), so Theorem~\ref{thm:B} contains
Theorem~\ref{thm:A}. We state Theorem~\ref{thm:A} separately because its hypotheses are natural and easy
to check, and because Theorem~\ref{thm:B} is derived from it, by comparing $\rho$ with a log-concave
majorant that agrees with $\rho$ near $b$.
\end{remark}

\begin{example}\label{ex:1y2}
\WN{Ex.~\ref{WN-ex:strict1y2}; Sect.~\ref{WN-sec:ex-square}}%
The weight $\rho(y)=1+y^2$ is not log-concave: $\ell''(y)=2(1-y^2)/(1+y^2)^2>0$ for $y<1$. It satisfies
(A1)--(A3) at every $b>u_2$, where $u_2\approx1.98029$ is the root $u>1$ of
$\log(1+u^2)=2u^2/(1+u^2)$, that is, of $T_u(0)=0$ (Example~\ref{ex:1y2verify}); so Theorem~\ref{thm:B}
gives the full expansion at every $b>u_2$. For $1<b<u_2$, $\ell$ is concave near $b$ and (A1), (A3)
hold, but (A2) fails, since $T_b(0)<0=\ell(0^+)$; so Theorem~\ref{thm:B} does not apply there. See
Figure~\ref{fig:tangent}.
\end{example}

\subsection{The operators \texorpdfstring{$Q_1$ and $Q_2$}{Q1 and Q2}}\label{ssec:Q1Q2}
\WN{Thm.~\ref{WN-thm:R1}, \ref{WN-thm:R2}}%
The first two operators after $Q_0=I$ are explicit. Recall that $\ell_k=\ell^{(k)}(b)$.
\begin{mainthm}\label{thm:C}
Under the hypotheses of Theorem~\ref{thm:A} or of Theorem~\ref{thm:B},
\begin{equation}\label{eq:Q1}
  Q_1=-\frac{1}{\ell_2}\Big(\frac{1}{n-1}\,\Delta_x+\partial_y^2\Big)-\frac{n-2}{\ell_1}\,\partial_y ,
\end{equation}
\begin{equation}\label{eq:Q2}
  Q_2=\sum_{m=1}^{4}c_{20m}\,\partial_y^m
  +\frac{1}{n-1}\,\Delta_x\big(c_{202}+c_{203}\,\partial_y+2c_{204}\,\partial_y^2\big)
  +\frac{3}{2(n-1)(n+1)\,\ell_2^2}\,\Delta_x^2 ,
\end{equation}
where
\begin{align*}
  c_{201}&=-\frac{(n-2)\,\ell_3}{\ell_1^2\,\ell_2}-\frac{(n-2)(n-3)\,\ell_2}{\ell_1^3}, &
  c_{203}&=\frac{n-2}{\ell_1\ell_2}-\frac{\ell_3}{\ell_2^3},\\
  c_{202}&=-\frac{(n-2)\,\ell_3}{\ell_1\,\ell_2^2}+\frac{(n-2)(n-3)}{2\,\ell_1^2}
          -\frac{\ell_4}{\ell_2^3}+\frac{3\,\ell_3^2}{2\,\ell_2^4}, &
  c_{204}&=\frac{1}{2\,\ell_2^2}.
\end{align*}
In particular, if $f\in L^\infty(\Hn)$ is $C^6$ near $(a,b)$, then
$\Bharm f(a,b)=f(a,b)+\alpha^{-1}Q_1f(a,b)+\alpha^{-2}Q_2f(a,b)+O(\alpha^{-3})$.
\end{mainthm}

\begin{remark}\label{rem:Cknown}
\WN{Sect.~\ref{WN-sec:jahn}; Rem.~\ref{WN-rem:R2checks}(3); Sect.~\ref{WN-sec:Bra25Q2}}%
For $\rho=y$, where $\ell_k=(-1)^{k-1}(k-1)!\,b^{-k}$, formula \eqref{eq:Q1} gives
$Q_1=\frac{b^2}{n-1}\Delta_x+{(2-n)\,b\,\partial_y}+b^2\partial_y^2$. This is the operator found in
\cite[Thm.~1]{Jahn2013}, where the half-space is $\R^n\times\R_+$, so that $n$ there is our $n-1$. Only $Q_1$ is
computed there; $Q_2$ for $\rho=y$ is given in Example~\ref{ex:rhoy}(b). For vertical symbols $f(x,y)=g(y)$ only the terms with $k=0$ act;
then $Q_1$ agrees with the operator printed in \cite[Thm.~2]{Bradik2025}, whereas the printed $Q_2$ needs a
correction (Remark~\ref{rem:Q2Bra}).
\end{remark}

\subsection{The diagonal of the kernel}\label{ssec:diag}
\WN{Prop.~\ref{WN-prop:diag}; Rem.~\ref{WN-rem:d1checks}; Thm.~\ref{WN-thm:strict}, Step~2 of the proof}%
The expansion of the kernel on the diagonal, that is, of \eqref{eq:diagonal}, is used in the proof of
Theorem~\ref{thm:A}, and it is of interest in itself.
\begin{mainthm}\label{thm:D}
Under the hypotheses of Theorem~\ref{thm:A} or of Theorem~\ref{thm:B},
\[
  \rho(b)^\alpha R_\alpha(b,b)\approx\alpha^{n-1}\,
  \frac{2^{3-2n}}{\pi^{(n-1)/2}\,\Gamma(\frac{n-1}{2})}\,\ell_1^{\,n-2}\,(-\ell_2)\,
  \Big(1+\sum_{j\ge1}d_j(b)\,\alpha^{-j}\Big).
\]
With $p:=n-2$, $\theta:=-\ell_2/\ell_1^2$ and $\gamma_i:=\ell_1^{\,i}\,\ell_{i+2}/\ell_2^{\,i+1}$
$(i=1,\dots,4)$,
\begin{equation}\label{eq:d1}
  d_1=\frac{\theta}{2}\big[p(p-1)+2p\gamma_1+\gamma_2-\gamma_1^2\big],
\end{equation}
\begin{equation}\label{eq:d2}
\begin{aligned}
  d_2=\theta^2\Big[&\tfrac16\gamma_4-\gamma_1\gamma_3-\tfrac23\gamma_2^2+\tfrac72\gamma_1^2\gamma_2-2\gamma_1^4\\
  &+p\Big(\tfrac12\gamma_3-\tfrac32\gamma_1\gamma_2-\tfrac34\gamma_2+\gamma_1^3+\tfrac14\gamma_1^2
   +\tfrac43\gamma_1-\tfrac34\Big)\\
  &+p^2\Big(\tfrac34\gamma_2-\tfrac14\gamma_1^2-2\gamma_1+\tfrac{11}8\Big)\\
  &+p^3\Big(\tfrac23\gamma_1-\tfrac34\Big)\\
  &+\tfrac18p^4\Big].
\end{aligned}
\end{equation}
\end{mainthm}

\begin{remark}\label{rem:Dknown}
\WN{Sect.~\ref{WN-sec:eng16}}%
Since $\ell'=\rho'/\rho$, the leading term, constant included, is that of \cite[Thm.~3, (10)]{Englis2016},
which is proved for suitable weights by means of the Siegel domain. Engli\v{s} notes
\cite[Sect.~5.1]{Englis2016} that the full expansion follows under the same hypotheses, but gives only its
leading coefficient. Theorem~\ref{thm:D} gives the expansion by a different method and under weaker hypotheses: $\rho$ need not be smooth
on $[0,\infty)$, vanish at $0$, or be strictly log-concave away from $b$. It also gives the first two corrections
$d_1$ and $d_2$ in closed form. For $\rho=y$ the diagonal is an explicit ratio of Gamma functions, which
confirms \eqref{eq:d1} and \eqref{eq:d2} (Example~\ref{ex:rhoy}(c)).
\end{remark}

\subsection{Dimension two}\label{ssec:dim2}
\WN{Thm.~\ref{WN-thm:harmonic2}; Rem.~\ref{WN-rem:harmonic2}(4),(5)}%
In dimension two, harmonic symbols are reproduced to all orders.
\begin{mainthm}\label{thm:E}
Let $n=2$, and let $\rho$ satisfy the hypotheses of Theorem~\ref{thm:A} or of Theorem~\ref{thm:B} at $b$.
Then $Q_jh(a,b)=0$ for every $j\ge1$ and every function $h$ harmonic near $(a,b)$. Consequently
$\Bharm h(a,b)=h(a,b)+O(\alpha^{-N})$ for every $N$ and every $h\in L^\infty(\mathbb H^2)$ that is harmonic
near $(a,b)$.
\end{mainthm}
For $n\ge3$ this fails already at order $\alpha^{-1}$. For harmonic $h$, $\Delta_xh=-\partial_y^2h$, so by
\eqref{eq:Q1}
\[
  Q_1h=-(n-2)\Big(\frac{\partial_y^2h}{(n-1)\,\ell_2}+\frac{\partial_yh}{\ell_1}\Big);
\]
for example $Q_1h(a,b)=-(n-2)/\ell'(b)\ne0$ for $h(x,y)=y$. For $n=2$, Theorem~\ref{thm:E} says
equivalently that each $Q_j$ factorizes as $S_j\Delta$, with $\Delta=\partial_x^2+\partial_y^2$ and $S_j$ a
polynomial in $\partial_x^2$ and $\partial_y$ with coefficients frozen at $b$ (Remark~\ref{rem:dim2}(c)).

\section{Preliminaries}\label{sec:prelim}

This section collects the one-dimensional facts on which the proofs rest. Horizontal Plancherel reduces
vertical symbols to a double integral in $(y,r)$ (Section~\ref{ssec:plancherel}); after the rescaling
$r=\alpha s$, the inner integral $\rt_\alpha$ is expanded by Laplace's method (Section~\ref{ssec:inner});
and the resulting measure is localized at $(y,s)=(b,s_b)$, where $s_b:=\ell'(b)/2$
(Section~\ref{ssec:localization}). We write $C_n:=(2\pi)^{1-n}|S^{n-2}|$. Since only large
$\alpha$ matters for the expansions, the estimates below are stated for $\alpha\ge1$. The constants $C,c,\eta>0$ in them
may depend on $\rho$, $n$, $b$ and the auxiliary parameters, but not on $\alpha$. Table~\ref{tab:notation} collects the
notation of this and the following sections.

\begin{table}[t]
\centering\small
\begin{tabular}{@{}lll@{}}
\toprule
$s=r/\alpha$, $s_b=\ell'(b)/2$ & rescaled frequency; the dominant value & Section~\ref{sec:prelim}\\
$N_\alpha[g](b)$ & the double integral for vertical symbols & Proposition~\ref{prop:ratio}\\
$\mu_b$, $p_b$ & law of $(y,r)$; the density of $r$ & \eqref{eq:mu}\\
$\nu_r$, $\kappa_j(r)$ & inner measure, the law of $y$ given $r$; its cumulants & \eqref{eq:mu}, \eqref{eq:cumulants}\\
$\Lambda(s)$, $u_s$ & supremum of $\ell(u)-2su$; its unique maximizer for $s$ near $s_b$ & Section~\ref{ssec:inner}, \eqref{eq:Lambda}\\
$L$ & exponential growth rate of $\rho$ & Section~\ref{ssec:inner}\\
$\phi_\alpha(s)$, $\Phi(s)$ & unnormalized density of $s$; its phase $\Lambda(s)+2bs$ & Section~\ref{ssec:localization}\\
$F(y,s)$ & phase of $\mu_b$ in $(y,s)$ & Section~\ref{ssec:localization}\\
$M_y$, $G_y$ & Fourier multiplier of the kernel; its logarithm & Lemma~\ref{lem:Wstructure}\\
$\Pi_k(r,y)$ & $|D^kM_y|^2/M_y^2$, for the moments of $|x-a|^{2k}$ & \eqref{eq:Pik}\\
$\mathcal M_{k,m}$ & asymptotic series of the local moments & Section~\ref{ssec:proofA}\\
$P_\alpha$, $\mathbb E_\tau$ & law of $s$; its integral over $|s-s_b|<\tau$ & Section~\ref{ssec:proofC}\\
\bottomrule
\end{tabular}
\medskip
\caption{Notation used in the proofs, in the order of appearance.}
\label{tab:notation}
\end{table}

\subsection{Horizontal Plancherel}\label{ssec:plancherel}
\WN{Lem.~\ref{WN-lem:rtbound}; Prop.~\ref{WN-prop:ratio}; Sect.~\ref{WN-sec:localization} (def.\ of $\mu_b$)}%
\begin{lemma}\label{lem:rtbound}
For every $\delta>0$, with $m_\delta:=\min_{[\delta/2,\delta]}\rho>0$,
\[
  \frac1{\rt_\alpha(r)}\le\frac{2}{\delta\,m_\delta^{\alpha}}\,e^{2\delta r}\qquad(r>0).
\]
Moreover $\rt_\alpha$ is non-increasing, so $1/\rt_\alpha$ is non-decreasing and bounded on bounded
intervals.
\end{lemma}

\begin{proof}
$\rt_\alpha(r)\ge\int_{\delta/2}^{\delta}\rho(y)^\alpha e^{-2ry}\dd y\ge\frac\delta2\,m_\delta^\alpha e^{-2r\delta}$.
Monotonicity is clear from the definition.
\end{proof}

With $\delta<b/2$, Lemma~\ref{lem:rtbound} shows that the integrals \eqref{eq:kernel} and
\eqref{eq:diagonal} converge absolutely.

\begin{proposition}[Ratio formula]\label{prop:ratio}
Let $g$ be bounded and measurable on $(0,\infty)$, and $f(x,y)=g(y)$. Then
\[
  \Bharm f(a,b)=\frac{N_\alpha[g](b)}{N_\alpha[1](b)},\qquad
  N_\alpha[g](b):=\int_0^\infty\!\!\int_0^\infty g(y)\,\rho(y)^\alpha\,r^{n-2}\,
  \frac{e^{-2(b+y)r}}{\rt_\alpha(r)^2}\dd r\dd y ,
\]
and $N_\alpha[1](b)=\int_0^\infty r^{n-2}e^{-2br}\rt_\alpha(r)^{-1}\dd r=R_\alpha(b,b)/C_n$.
\end{proposition}

\begin{proof}
By \eqref{eq:kernel}, the Fourier transform in $x$ of $R_\alpha(\cdot,y;a,b)$ is
$e^{-ia\cdot\xi-(b+y)|\xi|}/\rt_\alpha(|\xi|)$, which lies in $L^1\cap L^2(\R^{n-1})$ by
Lemma~\ref{lem:rtbound}. Since $R_\alpha$ is real, Plancherel's theorem and polar coordinates give
\[
  \int_{\R^{n-1}}R_\alpha(x,y;a,b)^2\dd x=C_n\int_0^\infty r^{n-2}\,\frac{e^{-2(b+y)r}}{\rt_\alpha(r)^2}\dd r .
\]
For $g\equiv1$, integrate against $\rho(y)^\alpha\dd y$ and use Tonelli's theorem. Where
$\rt_\alpha(r)<\infty$, the identity
\[
  \int_0^\infty\rho(y)^\alpha e^{-2(b+y)r}\dd y=e^{-2br}\rt_\alpha(r)
\]
cancels one factor of the denominator; where $\rt_\alpha(r)=\infty$, both integrands vanish. This gives the formula
for $N_\alpha[1](b)$, which is finite by Lemma~\ref{lem:rtbound} and equals $R_\alpha(b,b)/C_n$ by
\eqref{eq:diagonal}. For bounded $g$ the integrand is dominated by $\|g\|_\infty$ times the one for
$g\equiv1$, so Fubini's theorem gives $\int_{\Hn}f\,R_\alpha(\cdot\,;a,b)^2\rho^\alpha=C_nN_\alpha[g](b)$.
Divide by $R_\alpha(b,b)=C_nN_\alpha[1](b)$.
\end{proof}

\pagebreak % layout only: keeps (9) on one page with the definitions of p_b and nu_r
Accordingly we use the probability measure on $(0,\infty)^2$
\begin{equation}\label{eq:mu}
  \mu_b(\mathrm dy\,\mathrm dr):=\frac{1}{N_\alpha[1](b)}\,\rho(y)^\alpha\,r^{n-2}\,\frac{e^{-2(b+y)r}}{\rt_\alpha(r)^2}\dd y\dd r
  =\nu_r(\mathrm dy)\,p_b(r)\dd r,
\end{equation}
where, for $r$ with $\rt_\alpha(r)<\infty$,
\[
  p_b(r):=\frac{r^{n-2}e^{-2br}}{N_\alpha[1](b)\,\rt_\alpha(r)},\qquad
  \nu_r(\mathrm dy):=\frac{\rho(y)^\alpha e^{-2ry}}{\rt_\alpha(r)}\dd y ,
\]
and $\mu_b$ gives no mass to the frequencies with $\rt_\alpha(r)=\infty$. Thus, under $\mu_b$, the frequency $r$ has
the density $p_b$, and, given $r$, the variable $y$ has the law $\nu_r$, which we call the \emph{inner measure}. When
$\nu_r$ is considered on its own, we write $u$ for its variable. By Proposition~\ref{prop:ratio},
$\Bharm f(a,b)=\mathbb E_{\mu_b}[g(y)]$ for vertical symbols. In other words, $y$ has the same law under the Berezin
measure $W_{a,b}$ as under $\mu_b$: the \emph{$y$-marginals} of the two measures coincide.

\subsection{The inner integral}\label{ssec:inner}
\WN{Sect.~\ref{WN-sec:inner}; Lem.~\ref{WN-lem:inner}; Prop.~\ref{WN-prop:stirling}; Ex.~\ref{WN-ex:stirling}; Lem.~\ref{WN-lem:cumulants}; proof of Prop.~\ref{WN-prop:moments}}%
An interior peak of the integrand of $\rt_\alpha(r)=\int_0^\infty e^{\alpha\ell(u)-2ru}\dd u$ satisfies
$\ell'(u)=2r/\alpha$ where $\ell$ is differentiable, and for fixed $r$ it moves with $\alpha$. There may be none: for
$\rho=1+y$ and $2r\ge\alpha$ the supremum is approached as $u\to0^+$. The peak is fixed by rescaling the frequency,
which is itself an integration variable in Proposition~\ref{prop:ratio}: with $r=\alpha s$,
\[
  \rt_\alpha(\alpha s)=\int_0^\infty e^{\alpha(\ell(u)-2su)}\dd u,\qquad
  \Lambda(s):=\sup_{u>0}\big(\ell(u)-2su\big)\in(-\infty,+\infty] .
\]
As a supremum of non-increasing affine functions of $s$, $\Lambda$ is convex and non-increasing.

Under (H1), the right derivative $\ell'_+$ of the concave function $\ell$ is non-increasing, and
non-negative since $\rho$ is non-decreasing. Its limit $L:=\lim_{u\to\infty}\ell'_+(u)\in[0,\infty)$ is the
exponential growth rate of $\rho$: $\ell(u)/u\to L$. If (H2) holds at $b$ as well, then $\ell'(b)>L$,
since $\ell'$ is strictly decreasing near $b$; thus $s_b>L/2$. Choose an open interval $J\ni b$ with
compact closure in $(0,\infty)$ on which $\ell$ is smooth and $\ell''<0$, and $\tau_0>0$ such that for
$|s-s_b|\le\tau_0$ the equation $\ell'(u)=2s$ has a solution $u_s$ in a fixed compact subinterval $K$ of
$J$. By concavity, $u_s$ maximizes $u\mapsto\ell(u)-2su$; it is the only maximizer, since a second one
would make $\ell$ affine between the two, contradicting $\ell''<0$ near $u_s$. Hence
$\Lambda(s)=\ell(u_s)-2su_s$ is smooth for $|s-s_b|\le\tau_0$, and
\begin{equation}\label{eq:Lambda}
  u_{s_b}=b,\qquad u_s'=\frac{2}{\ell''(u_s)},\qquad \Lambda'(s)=-2u_s,\qquad
  \Lambda''(s)=-\frac{4}{\ell''(u_s)}>0 .
\end{equation}

\begin{lemma}\label{lem:inner}
Assume {\rm(H1)}.
\begin{enumerate}
  \item[(a)] $\rt_\alpha(r)<\infty$ if and only if $r>\alpha L/2$. On $(\alpha L/2,\infty)$, $\rt_\alpha$ is
        decreasing and the mean $\kappa_1(r)$ of $\nu_r$ is non-increasing.
  \item[(b)] For every $k\ge1$ and $s_1>L/2$, $\sup\{\mathbb E_{\nu_{\alpha s}}[u^k]:s\ge s_1,\ \alpha\ge1\}<\infty$.
  \item[(c)] For $s>L/2$ and $\alpha\ge1$, $\rt_\alpha(\alpha s)\le e^{(\alpha-1)\Lambda(s)}\,\rt_1(s)$.
  \item[(d)] For every compact interval $[s_1,s_2]\subset(L/2,\infty)$ and every $\varepsilon>0$ there is
        $c>0$ with $\rt_\alpha(\alpha s)\ge c\,e^{\alpha(\Lambda(s)-\varepsilon)}$ for $s\in[s_1,s_2]$ and
        $\alpha\ge1$.
\end{enumerate}
\end{lemma}

\begin{proof}
(a) Since $\ell'_+\ge L$, $\ell(u)\ge\ell(1)+L(u-1)$ for $u\ge1$, so $\rt_\alpha(r)=\infty$ if $2r\le\alpha L$.
Since $\ell'_+\to L$, for every $\varepsilon>0$ we have $\ell(u)\le C_\varepsilon+(L+\varepsilon)u$, and $\rho$ is
bounded near $0$; so for $2r>\alpha L$ the integrand decays exponentially, locally uniformly in $r$. Hence
$\rt_\alpha(r)<\infty$, and we may differentiate under the integral sign:
$(\log\rt_\alpha)'=-2\kappa_1$ and $(\log\rt_\alpha)''=4\operatorname{Var}_{\nu_r}\ge0$, so $\kappa_1'\le0$.

(c) The function $h_s(u):=\ell(u)-2su-\Lambda(s)$ is $\le0$, so $e^{\alpha h_s}\le e^{h_s}$ for $\alpha\ge1$.

(d) Extend $\ell$ to $u=0$ by its limit $\ell(0^+)\in[-\infty,\infty)$. Since $\ell(u)/u\to L<2s_1$,
$\ell(u)-2su\to-\infty$ as $u\to\infty$, uniformly in $s\in[s_1,s_2]$; and $\Lambda(s)\ge\ell(1)-2s_2$. Hence the points
$u_0$ with $\ell(u_0)-2su_0\ge\Lambda(s)-\varepsilon/2$ lie in a fixed compact interval $[u_-,u_+]\subset[0,\infty)$, with
$u_->0$ if $\ell(0^+)=-\infty$. Such points exist for every $s$, since the supremum is attained or approached as
$u\to0^+$. By uniform continuity of $\ell$ on $[u_-,u_++1]$ there is $\lambda\in(0,1]$ such that
$\ell(u)-2su\ge\Lambda(s)-\varepsilon$ on $[u_0,u_0+\lambda]$, for all these $u_0$ and $s$. Integrating over this interval
gives $\rt_\alpha(\alpha s)\ge\lambda e^{\alpha(\Lambda(s)-\varepsilon)}$.

(b) We prove (b) last, since it uses (d). Fix $k$ and $s_1$. For $s>L/2$ we may differentiate under the integral sign,
as in (a):
$\frac{\mathrm d}{\mathrm ds}\mathbb E_{\nu_{\alpha s}}[u^k]=-2\alpha\operatorname{Cov}_{\nu_{\alpha s}}(u^k,u)\le0$, since
$\operatorname{Cov}(u^k,u)=\frac12\mathbb E\big[(u^k-\tilde u^k)(u-\tilde u)\big]\ge0$ for an independent copy
$\tilde u$ of $u$. So it suffices to take $s=s_1$. Put $c_0:=s_1-L/2$ and choose $U$ with $\ell'_+(U)\le L+c_0$.
Then the right derivative of $h_{s_1}$ is at most $-c_0$ on $[U,\infty)$, and since $h_{s_1}\le0$,
$h_{s_1}(u)\le-c_0(u-U)$ for $u\ge U$. Together with (d) for $\varepsilon=c_0/2$, this shows that the part
of $\nu_{\alpha s_1}$ beyond $U+1$ contributes $O(e^{-c_0\alpha/2})$ to $\mathbb E_{\nu_{\alpha s_1}}[u^k]$, so that
$\mathbb E_{\nu_{\alpha s_1}}[u^k]\le(U+1)^k+1$ for large $\alpha$. For $\alpha$ in a compact subset of $[1,\infty)$,
it is bounded by continuity.
\end{proof}

\begin{proposition}[Generalized Stirling formula]\label{prop:stirling}
Assume {\rm(H1)}, and {\rm(H2)} at $b$. Let $q$ be measurable on $(0,\infty)$ and smooth on $J$, with
$|q(u)|\le C(1+u)^M$ for some $C,M\ge0$. Then, uniformly for $|s-s_b|\le\tau_0$,
\begin{equation}\label{eq:stirling}
  \int_0^\infty q(u)\,e^{\alpha(\ell(u)-2su)}\dd u\approx e^{\alpha\Lambda(s)}
  \sqrt{\frac{2\pi}{\alpha\,|\ell''(u_s)|}}\,\Big(q(u_s)+\sum_{k\ge1}c_k[q](s)\,\alpha^{-k}\Big),
\end{equation}
where $c_k[q](s)$ is a polynomial in the derivatives of $q$ and $\ell$ at $u_s$ and in $1/\ell''(u_s)$. For
$q\equiv1$ the left-hand side is $\rt_\alpha(\alpha s)$, and $c_k(s):=c_k[1](s)$ satisfies
\[
  c_1(s)=\Big[\frac{\ell''''}{8\,\ell''^{2}}-\frac{5\,\ell'''^{2}}{24\,\ell''^{3}}\Big](u_s);
\]
after division by $e^{\alpha\Lambda(s)}$, the expansion \eqref{eq:stirling} may be differentiated in $s$ term by
term, uniformly for $|s-s_b|\le\tau_0$.
\end{proposition}

\begin{proof}
This is Laplace's method for the phase $2su-\ell(u)$, which has its only minimum at $u_s$, with
non-degenerate second derivative $-\ell''(u_s)$; see \cite[\S2.3(iii)]{NISTDLMF}, applied on each side of $u_s$, and
\cite{Fedoryuk1987}. The value of $c_1$ follows from the Gaussian moments $3$ and $15$ of orders four and six; the
formula is also in \cite[(2.4.15)--(2.4.16)]{NISTDLMF}, stated there for analytic functions. For the uniformity and for the
derivatives in $s$ we give the proof, which needs $\ell$ and $q$ to be smooth only on $J$. Choose a closed interval
$J'\subset J$ and $\tau_1>0$ such that $[u-\tau_1,u+\tau_1]\subset J'$ for every $u\in K$. On $J'$ the derivatives of
$\ell$ and $q$ of each fixed order are bounded, and $-\ell''\ge m_0$ for some $m_0>0$. Moreover
$h_s=\ell-2s\,\mathrm{id}-\Lambda(s)$ is concave with maximum $0$ at $u_s$, so for $0<\tau\le\tau_1$ we have
$h_s(u)\le-\frac{m_0\tau}{2}|u-u_s|$ for $|u-u_s|\ge\tau$. With $|q(u)|\le C(1+u)^M$, the part of the integral with
$|u-u_s|\ge\tau$ is therefore $O(e^{\alpha(\Lambda(s)-c)})$ for some $c>0$, uniformly in $s$.

For the derivatives in $s$, insert a smooth cutoff $\chi(u-u_s)$, equal to $1$ for $|u-u_s|\le\tau/2$ and to $0$
for $|u-u_s|\ge\tau$. Outside the cutoff, a fixed number of $s$-derivatives of $q(u)e^{\alpha h_s(u)}$ produces
factors polynomial in $\alpha$ and $u$, which the exponential bound absorbs. Inside, by Taylor's formula with
integral remainder, $-2h_s(u)/(u-u_s)^2=2\int_0^1(1-\theta)\,(-\ell'')\big(u_s+\theta(u-u_s)\big)\dd\theta$ is smooth in
$(s,u)$ and at least $m_0$, so
\[
  v=(u-u_s)\sqrt{-2h_s(u)/(u-u_s)^2}
\]
is a smooth change of variable with $h_s=-v^2/2$; decreasing $\tau$, it is invertible uniformly in $s$. Then
$e^{-\alpha\Lambda(s)}\int\chi q\,e^{\alpha(\ell(u)-2su)}\dd u=\int e^{-\alpha v^2/2}a(s,v)\dd v$, with a smooth amplitude $a$,
supported in a fixed compact set, whose derivatives in $(s,v)$ are bounded uniformly. Expanding $a$ and its
$s$-derivatives in Taylor series at $v=0$ gives \eqref{eq:stirling} together with its $s$-derivatives, uniformly.
\end{proof}

For $\rho=y$, $\rt_\alpha(\alpha s)=\Gamma(\alpha+1)(2\alpha s)^{-\alpha-1}$, and
Proposition~\ref{prop:stirling} is Stirling's formula, with $c_1=\frac1{12}$.

\emph{Cumulants of the inner measure.} For $r>\alpha L/2$ let $\kappa_j(r)$ be the $j$-th cumulant of
$\nu_r$. Since the cumulant generating function of $\nu_r$ is $t\mapsto\log\rt_\alpha(r-t/2)-\log\rt_\alpha(r)$ (the
measure $\rho(u)^\alpha\dd u$ itself need not be finite),
\begin{equation}\label{eq:cumulants}
  \frac{\mathrm d^j}{\mathrm dr^j}\log\rt_\alpha(r)=(-2)^j\kappa_j(r)\qquad(j\ge1).
\end{equation}
Under (H1)--(H2), Proposition~\ref{prop:stirling} and $\frac{\mathrm d}{\mathrm dr}=\alpha^{-1}\frac{\mathrm d}{\mathrm ds}$ give
full expansions of $\kappa_j(\alpha s)$ in powers of $\alpha^{-1}$, uniformly for $|s-s_b|\le\tau_0$; by
\eqref{eq:Lambda},
\begin{equation}\label{eq:kappa}
\begin{gathered}
  \kappa_1(\alpha s)=u_s+\frac{\ell'''(u_s)}{2\alpha\,\ell''(u_s)^2}+O(\alpha^{-2}),\\
  \kappa_2(\alpha s)=-\frac{1}{\alpha\,\ell''(u_s)}+O(\alpha^{-2}),\qquad
  \kappa_j(\alpha s)=O(\alpha^{1-j})\quad(j\ge3).
\end{gathered}
\end{equation}
So $\nu_{\alpha s}$ is concentrated at $u_s$, with width of order $\alpha^{-1/2}$.

\subsection{The phase and localization}\label{ssec:localization}
\WN{Prop.~\ref{WN-prop:max}; Lem.~\ref{WN-lem:localize}}%
By \eqref{eq:mu} and Proposition~\ref{prop:stirling}, with $r=\alpha s$, the unnormalized density
$\rho(y)^\alpha r^{n-2}e^{-2(b+y)r}\rt_\alpha(r)^{-2}$, in the variables $(y,s)$, is, near $s_b$, $\alpha^n e^{\alpha F(y,s)}$
times a smooth amplitude with an expansion in powers of $\alpha^{-1}$. After division by $N_\alpha[1](b)$, whose
expansion is obtained in Section~\ref{sec:diagonal}, the density of $\mu_b$ is $\alpha e^{\alpha(F(y,s)+\ell(b))}$ times
such an amplitude. Its $s$-marginal has density proportional to
\[
  \phi_\alpha(s):=\frac{s^{n-2}e^{-2\alpha bs}}{\rt_\alpha(\alpha s)},\qquad\text{where}\qquad
  F(y,s):=\ell(y)-2s(b+y)-2\Lambda(s),\quad \Phi(s):=\Lambda(s)+2bs .
\]

\begin{lemma}\label{lem:phase}
Assume {\rm(H1)}, and {\rm(H2)} at $b$.
\begin{enumerate}
  \item[(i)] $\Phi(s)\ge\ell(b)$ for all $s>0$, with equality only at $s=s_b$. Near $s_b$, $\Phi$ is
        smooth, with $\Phi'(s_b)=0$ and $\Phi''(s_b)=-4/\ell''(b)>0$.
  \item[(ii)] $F(y,s)\le-\ell(b)$ for all $y,s>0$, with equality only at $(y,s)=(b,s_b)$, and
        \[
          \operatorname{Hess}F(b,s_b)=\begin{pmatrix}\ell_2&-2\\-2&8/\ell_2\end{pmatrix}
        \]
        is negative definite.
\end{enumerate}
\end{lemma}

\begin{proof}
(i) Taking $u=b$ in the definition of $\Lambda$ gives $\Phi(s)\ge\ell(b)$, with equality if and only if $b$
maximizes $u\mapsto\ell(u)-2su$, that is, $2s$ lies in the superdifferential of the concave function $\ell$
at $b$; as $\ell$ is differentiable at $b$, this means $s=s_b$. The rest follows from \eqref{eq:Lambda}.

(ii) For all $y,s>0$,
\[
  F(y,s)+\ell(b)=-\big[\Phi(s)-\ell(b)\big]-\big[\Lambda(s)+2sy-\ell(y)\big],
\]
and both brackets are non-negative, the second by the definition of $\Lambda$ with $u=y$. The first
vanishes only at $s=s_b$; then the second vanishes only if $y$ maximizes $u\mapsto\ell(u)-2s_bu$, that
is, $y=u_{s_b}=b$. Finally $F_{yy}=\ell''(y)$, $F_{ys}=-2$ and $F_{ss}=-2\Lambda''(s)=8/\ell''(u_s)$; at
$(b,s_b)$ the determinant is $4$ and $F_{yy}<0$.
\end{proof}

\begin{lemma}[Localization]\label{lem:localize}
Assume {\rm(H1)}, and {\rm(H2)} at $b$. For every sufficiently small $\tau>0$ there are $C,\eta>0$ such
that for $\alpha\ge1$, with $r=\alpha s$:
\begin{enumerate}
  \item[(i)] $\displaystyle\int_{|s-s_b|\ge\tau}\phi_\alpha(s)\dd s\le Ce^{-\alpha(\ell(b)+2\eta)}$ and
        $\displaystyle\int_{|s-s_b|<\tau}\phi_\alpha(s)\dd s\ge C^{-1}\alpha^{-1/2}e^{-\alpha\ell(b)}$;
  \item[(ii)] $\nu_{\alpha s}\big(\{|u-u_s|\ge\tau\}\big)\le Ce^{-\eta\alpha}$ for $|s-s_b|\le\tau_0$;
  \item[(iii)] $\mu_b\big(\{|s-s_b|\ge\tau\}\cup\{|y-b|\ge\tau\}\big)\le Ce^{-\eta\alpha}$. In particular,
        ${W_{a,b}\big(\{|y-b|\ge\tau\}\big)}\le Ce^{-\eta\alpha}$.
\end{enumerate}
\end{lemma}

\begin{proof}
Take $\tau<\min(\tau_0,\,s_b-L/2)$. Recall that $\phi_\alpha=0$ for $s\le L/2$ (Lemma~\ref{lem:inner}(a)).

(i) \emph{Near $s_b$.} By Lemma~\ref{lem:inner}(c), and since $\rt_1$ is finite and non-increasing on
$[s_b-\tau,\infty)$, $\rt_\alpha(\alpha s)\le Ce^{\alpha\Lambda(s)}$ for $|s-s_b|<\tau$. With
Lemma~\ref{lem:phase}(i), $\phi_\alpha(s)\ge ce^{-\alpha\Phi(s)}\ge ce^{-\alpha\ell(b)-C\alpha(s-s_b)^2}$, and
integration gives the lower bound.

\emph{Small $s$.} For every $u>0$, $\Lambda(s)+bL\ge\ell(u)-2su+bL\to\ell(u)-L(u-b)$ as $s\downarrow L/2$,
and $\ell(u)-L(u-b)>\ell(b)$ for $u>b$ close to $b$, since $\ell'(b)>L$. So there are
$s_1\in(L/2,s_b-\tau)$ and $\eta>0$ with $\Lambda(s_1)+bL\ge\ell(b)+3\eta$. For $L/2<s\le s_1$, the
monotonicity of $\rt_\alpha$ and Lemma~\ref{lem:inner}(d) give
$\phi_\alpha(s)\le s_1^{n-2}e^{-\alpha bL}/\rt_\alpha(\alpha s_1)\le Ce^{-\alpha(bL+\Lambda(s_1)-\eta)}
\le Ce^{-\alpha(\ell(b)+2\eta)}$.

\emph{Large $s$.} By Lemma~\ref{lem:rtbound} with $\delta=b/2$,
$\phi_\alpha(s)\le Cs^{n-2}e^{-\alpha(bs+\log m_{b/2})}$. Choose $S_0>s_b+\tau$ with
$bS_0/2+\log m_{b/2}\ge\ell(b)+2\eta$; then $\phi_\alpha(s)\le Cs^{n-2}e^{-\alpha bs/2}e^{-\alpha(\ell(b)+2\eta)}$
for $s\ge S_0$, and $s^{n-2}e^{-\alpha bs/2}\le s^{n-2}e^{-bs/2}$ is integrable.

\emph{Middle range.} On the compact set $[s_1,S_0]\setminus(s_b-\tau,s_b+\tau)$ the continuous function
$\Phi$ is bounded below by $\ell(b)+3\eta$, decreasing $\eta$ if necessary (Lemma~\ref{lem:phase}(i)). With
Lemma~\ref{lem:inner}(d) for $\varepsilon=\eta$, $\phi_\alpha(s)\le Ce^{-\alpha(\Phi(s)-\eta)}\le
Ce^{-\alpha(\ell(b)+2\eta)}$ there.

(ii) Let $|s-s_b|\le\tau_0$ and $h_s=\ell-2s\,\mathrm{id}-\Lambda(s)$, and let $m_0>0$ and $M$ be bounds for
$-\ell''$ from below and above on the closed interval $J'$ of the proof of Proposition~\ref{prop:stirling};
decreasing $\tau$, we may assume $\tau\le\tau_1$, so that $[u_s-\tau,u_s+\tau]\subset J'$. As in that proof, $h_s(u)\le-\frac{m_0\tau}{2}|u-u_s|$ for $|u-u_s|\ge\tau$. Hence
$\int_{|u-u_s|\ge\tau}e^{\alpha h_s}\le e^{-(\alpha-1)m_0\tau^2/2}\int_0^\infty e^{h_s}$, and
$\int_0^\infty e^{h_s}=e^{-\Lambda(s)}\rt_1(s)$ is bounded. On the other hand $h_s(u)\ge-\frac M2(u-u_s)^2$ for
$|u-u_s|\le\tau$, so $\int_0^\infty e^{\alpha h_s}\ge2e^{-M/2}\alpha^{-1/2}$ for $\alpha\ge\tau^{-2}$. The ratio
of the two integrals is $\nu_{\alpha s}(\{|u-u_s|\ge\tau\})$. For
$1\le\alpha<\tau^{-2}$, the bound holds as soon as $C\ge e^{\eta/\tau^2}$, since $\nu_{\alpha s}$ is a probability measure.

(iii) By (i), the $s$-marginal of $\mu_b$, whose density is proportional to $\phi_\alpha$, gives mass
$O(\alpha^{1/2}e^{-2\eta\alpha})$ to $\{|s-s_b|\ge\tau\}$. By \eqref{eq:Lambda}, $|u_s-b|\le C_1|s-s_b|$ with some $C_1\ge1$; so
if $|s-s_b|<\tau/(2C_1)$ and $|y-b|\ge\tau$, then $|y-u_s|\ge\tau/2$. Applying (i) with $\tau/(2C_1)$ and
(ii) with $\tau/2$ to the decomposition \eqref{eq:mu} proves (iii), after decreasing $\eta$. The last
statement holds because the $y$-marginals of $W_{a,b}$ and $\mu_b$ coincide.
\end{proof}

\section{The diagonal kernel}\label{sec:diagonal}
\WN{Prop.~\ref{WN-prop:diag}; Rem.~\ref{WN-rem:d1checks}}%

In this section we prove Theorem~\ref{thm:D} under (H1)--(H2). Under the hypotheses of
Theorem~\ref{thm:B} it is reduced to this case in Section~\ref{sec:beyond}. The proof also gives the full
expansion of $N_\alpha[1](b)=R_\alpha(b,b)/C_n$, with coefficients expressed through the derivatives of $\ell$ at
$b$, which is used in Section~\ref{sec:proofA}. We use the notation of
Section~\ref{sec:prelim}; in particular $\phi_\alpha(s)=s^{n-2}e^{-2\alpha bs}/\rt_\alpha(\alpha s)$,
$\Phi(s)=\Lambda(s)+2bs$ and $C_n=(2\pi)^{1-n}|S^{n-2}|$.

\begin{proof}[Proof of Theorem~\ref{thm:D} under {\rm(H1)}--{\rm(H2)}]
\emph{Localization.} By \eqref{eq:diagonal} with $r=\alpha s$,
\[
  R_\alpha(b,b)=C_n\,\alpha^{n-1}\int_0^\infty\phi_\alpha(s)\dd s .
\]
Fix a small $\tau>0$. By Lemma~\ref{lem:localize}(i), the integral over $\{|s-s_b|\ge\tau\}$ is at most
$C\alpha^{1/2}e^{-2\eta\alpha}$ times the integral over $\{|s-s_b|<\tau\}$. Up to a factor
$1+O(e^{-\eta\alpha})$, which does not affect the asymptotic series, we may therefore integrate over
$|s-s_b|<\tau$ only.

\emph{Laplace's method.} For $|s-s_b|<\tau$, Proposition~\ref{prop:stirling} gives
\[
  \phi_\alpha(s)=\sqrt{\frac{\alpha}{2\pi}}\;g(s)\,J_\alpha(s)^{-1}e^{-\alpha\Phi(s)},\qquad
  g(s):=s^{n-2}\,|\ell''(u_s)|^{1/2},
\]
where $J_\alpha(s)\approx1+\sum_{k\ge1}c_k(s)\alpha^{-k}$ uniformly in $s$. By Lemma~\ref{lem:phase}(i), $\Phi$
has its minimum $\ell(b)$ only at $s_b$, and $\Phi''(s_b)=-4/\ell_2>0$. Laplace's method, with the
amplitude $g\,J_\alpha^{-1}$, therefore gives
\[
\begin{aligned}
  \int_{|s-s_b|<\tau}\phi_\alpha(s)\dd s&\approx\sqrt{\frac{\alpha}{2\pi}}\,e^{-\alpha\ell(b)}
  \sqrt{\frac{2\pi}{\alpha\,\Phi''(s_b)}}\;g(s_b)\Big(1+\sum_{j\ge1}d_j(b)\,\alpha^{-j}\Big)\\
  &=\frac{s_b^{n-2}\,|\ell_2|}{2}\,e^{-\alpha\ell(b)}\Big(1+\sum_{j\ge1}d_j(b)\,\alpha^{-j}\Big),
\end{aligned}
\]
where each $d_j(b)$ is a polynomial in finitely many of the ratios $g^{(i)}(s_b)/g(s_b)$, the derivatives
$\Phi^{(i)}(s_b)$, $1/\Phi''(s_b)$ and the derivatives of the $c_k$ at $s_b$. Hence, by \eqref{eq:Lambda}, $d_j(b)$
is a polynomial in $p=n-2$ and finitely many of $\ell_3,\ell_4,\dots$, with coefficients that are Laurent
polynomials in $\ell_1$ and $\ell_2$. Since $e^{-\alpha\ell(b)}=\rho(b)^{-\alpha}$, $s_b=\ell_1/2$ and
$C_n2^{1-n}=2^{3-2n}\pi^{-(n-1)/2}/\Gamma(\frac{n-1}2)$, this is the expansion of Theorem~\ref{thm:D}.

\emph{The coefficient $d_1$.} Write $\Phi_k:=\Phi^{(k)}(s_b)$ and evaluate $g$ and its derivatives at
$s_b$. The second term of Laplace's method, together with the factor $J_\alpha^{-1}=1-c_1\alpha^{-1}+O(\alpha^{-2})$,
gives
\[
  d_1=\frac{g''}{2g\,\Phi_2}-\frac{g'\Phi_3}{2g\,\Phi_2^2}-\frac{\Phi_4}{8\Phi_2^2}
      +\frac{5\Phi_3^2}{24\Phi_2^3}-c_1(s_b).
\]
By \eqref{eq:Lambda}, $\Phi'(s)=2b-2u_s$ and $u_s'=2/\ell''(u_s)$, so
\[
  \Phi_2=-\frac{4}{\ell_2},\qquad \Phi_3=\frac{8\ell_3}{\ell_2^3},\qquad
  \Phi_4=\frac{16\ell_4}{\ell_2^4}-\frac{48\ell_3^2}{\ell_2^5},
\]
and, at $s_b=\ell_1/2$,
\[
  \frac{g'}{g}=\frac{2(n-2)}{\ell_1}+\frac{\ell_3}{\ell_2^2},\qquad
  \frac{g''}{g}=\Big(\frac{g'}{g}\Big)^2-\frac{4(n-2)}{\ell_1^2}+\frac{2\ell_4}{\ell_2^3}-\frac{4\ell_3^2}{\ell_2^4},
  \qquad c_1(s_b)=\frac{\ell_4}{8\ell_2^2}-\frac{5\ell_3^2}{24\ell_2^3}.
\]
Substituting gives
\[
  d_1=-\frac{(n-2)(n-3)\,\ell_2}{2\ell_1^2}-\frac{(n-2)\,\ell_3}{\ell_1\ell_2}
      -\frac{\ell_4}{2\ell_2^2}+\frac{\ell_3^2}{2\ell_2^3},
\]
which is \eqref{eq:d1} in the notation $\theta$, $\gamma_1$, $\gamma_2$, $p$ of Theorem~\ref{thm:D}.

\emph{The coefficient $d_2$.}\WN{Sect.~\ref{WN-sec:recurrence}} One order further, $\ell_5$ and $\ell_6$ enter. The
following scheme uses only Taylor polynomials and Gaussian moments; it gives $d_1$ again and $d_2$, and in
Section~\ref{ssec:proofC} also $Q_2$.

Put $t:=-\ell_1/\ell_2>0$, and replace $\ell(y)$ by $\theta\,\ell(ty)$ at the point $b/t$, with
$\theta=-\ell_2/\ell_1^2>0$ as in Theorem~\ref{thm:D}. The new jet has $\ell_1=1$, $\ell_2=-1$ and
$\ell_{i+2}=(-1)^{i+1}\gamma_i$, that is, $(\gamma_1,\gamma_2,\gamma_3,\gamma_4)=(\ell_3,-\ell_4,\ell_5,-\ell_6)$. By the
homogeneity and scaling in Remark~\ref{rem:dchecks}, $d_j$ is $\theta^j$ times its value for the new jet. So let
$\ell_1=1$ and $\ell_2=-1$; then $s_b=\frac12$. Put $h:=\alpha^{-1/2}$, $p:=n-2$, $y=b+hx$ and $2s=1+hz$. In this
scheme $x$, $z$, $W$, $R$ and $V$ are local notation: $x$ and $z$ are the rescaled variables $y$ and $s$, not horizontal
ones. Then
\[
  \alpha\big(\ell(y)-2sy\big)=\alpha\big(\ell(b)-2sb\big)-\frac{x^2}2-zx+\sum_{j=3}^{6}\frac{\ell_j}{j!}\,h^{j-2}x^j
  +O\big(h^5|x|^7\big).
\]
Let $\mathbb E_x$ denote the average over $x\sim N(-z,1)$ and $\mathbb E_z$ the average over $z\sim N(0,1)$. Working
modulo $h^5$, put
\[
  W:=\exp\Big(\sum_{j=3}^{6}\frac{\ell_j}{j!}\,h^{j-2}x^j\Big),\qquad R:=(\mathbb E_x[W])^{-1},\qquad V:=(1+hz)^p,\qquad
  D_0:=\mathbb E_z[VR].
\]
The inner integral is formally $\rt_\alpha(\alpha s)=\sqrt{2\pi}\,h\,e^{\alpha(\ell(b)-2sb)}e^{z^2/2}R^{-1}$, since
$x^2/2+zx={(x+z)^2/2}-z^2/2$. In
$\phi_\alpha(s)=s^{n-2}e^{-2\alpha bs}/\rt_\alpha(\alpha s)$ the factor $e^{-z^2/2}$ is the standard Gaussian weight, and
$s^{n-2}$ is proportional to $V$. Hence $\int\phi_\alpha\dd s$, divided by its leading term, is
$D_0=1+d_1h^2+d_2h^4$ modulo $h^5$. All quantities are polynomials in $h$, $z$, $x$, $p$ and $\ell_3,\dots,\ell_6$, and the
Gaussian averages follow from $\mathbb E_x[x^k]=\sum_i\binom ki(-z)^{k-i}\,\mathbb E[N^i]$, with $N\sim N(0,1)$, and
$\mathbb E_z[z^{2j}]=(2j-1)!!$. The odd powers $h$ and $h^3$ cancel. The evaluation, carried out using a
computer algebra system, gives $d_1=\frac12\big[p(p-1)+2p\ell_3-\ell_4-\ell_3^2\big]$ again, and $d_2$ as in \eqref{eq:d2}.
Worksheets for $d_1$, $d_2$, $Q_1$ and $Q_2$ are attached to the arXiv version of this paper as ancillary files.

\emph{Justification of the scheme.} By the first part of the proof the integral has an expansion in integer powers of
$\alpha^{-1}$, so an error $O(h^5)$ suffices. By Lemma~\ref{lem:localize}(i),(ii) we may restrict to $|s-s_b|<\tau$ and, in
the inner integral, to $|y-b|<\delta$, at a relative cost $O(\alpha^{-\infty})$. There $\phi_\alpha$, relative to its
maximum, is at most $Ce^{-cz^2}$ (Lemma~\ref{lem:phase}(i)), so we may further restrict to $|z|\le h^{-1/10}$. For such
$z$, the maximum point of the inner integral satisfies $(u_s-b)/h=-z+O(hz^2)$ by \eqref{eq:Lambda}. By the strict
concavity of $\ell$ near $u_s$, and the linear bound away from $u_s$ in the proof of Proposition~\ref{prop:stirling}, the
part of the inner integral with $|x+z|>h^{-1/10}$, also when weighted by a fixed polynomial, is $O(\alpha^{-\infty})$
relative to the whole.

In the box $|z|,|x+z|\le h^{-1/10}$ we have $h|x|^3\le8h^{7/10}$. So the exponent in $W$, including
the Taylor remainder $O(h^5|x|^7)$ of the phase, is $O\big(h(1+|x|)^3\big)=o(1)$, and Taylor's formula for the exponential
gives $W$ modulo $h^5$ with an error $O\big(h^5(1+|x|)^M\big)$ for a fixed $M$. After averaging over $x$, the error is
$O\big(h^5(1+|z|)^M\big)$. The coefficient of $h^k$ in $\mathbb E_x[W]$ is a polynomial in $z$ of degree at most $3k$, so
$\mathbb E_x[W]=1+O(h^{7/10})$ uniformly, and $R$, obtained with finitely many terms of the geometric series, has an error of
the same type, with a larger $M$.

Integrating against the outer Gaussian weight gives an error $O(h^5)$. Finally, the
truncated quantities are polynomials, so replacing their averages over the box by averages over the whole line costs
$O(e^{-ch^{-1/5}})$; the unexpanded exponential is never integrated over the whole line.
\end{proof}

\begin{remark}\label{rem:dchecks}
\WN{Rem.~\ref{WN-rem:diagscaling}; Rem.~\ref{WN-rem:d1checks}}%
Since the weights $(\rho^\lambda)^\alpha$ and $\rho^{\lambda\alpha}$ coincide, and a dilation with factor $t$ multiplies
the kernel by a power of $t$, each $d_j$ is homogeneous of degree $-j$ under $\ell\mapsto\lambda\ell$ and invariant under
dilations. Together with the algebraic structure found in the proof (a polynomial in $p$ and
$\ell_3,\ell_4,\dots$ with coefficients that are Laurent polynomials in $\ell_1,\ell_2$), this is why $d_j$ is $\theta^j$
times a polynomial in $p$ and the $\gamma_i$. In the notation of Remark~\ref{rem:Q2Bra}, \eqref{eq:d1} can also be written as
$d_1=\frac12(\mathcal L_\rho\psi)(b)$, with $\mathcal L_\rho=-\frac1{\ell''}\partial_y^2-\frac{n-2}{\ell'}\partial_y$ and
$\psi=\log\big(-\frac14\ell''\,\ell'^{\,n-2}\big)$. For suitable weights, this is
$\frac12(\tilde\Delta\log\chi)(0,ib)$ on the Siegel domain, where $\tilde\Delta$ is the Laplace--Beltrami operator of the
metric with the potential $-\log\rho(\operatorname{Im}w-|z|^2)$. Since $R_\alpha(b,b)$ is a constant multiple of the Siegel-domain
kernel on the diagonal \cite[Cor.~1]{Bradik2025}, this agrees with \cite[Remark~(1) after Thm.~11]{Englis2002},
provided that the formula for $b_1$ there is understood as one for the ratio $b_1/b_0$.
\end{remark}

\section{Proof of Theorem A}\label{sec:proofA}

The proof has three parts. Rotation invariance and Pizzetti's formula reduce the Berezin transform of a
Taylor polynomial to the moments $\int|x-a|^{2k}(y-b)^m\dd W_{a,b}$ (Section~\ref{ssec:measure}). By
Plancherel's theorem, a horizontal moment is an integral of $\xi$-derivatives of the Fourier multiplier of
the kernel, and after a frequency split these are controlled by the measure $\mu_b$ of
Section~\ref{sec:prelim}; this gives tail estimates and local moments with full expansions
(Section~\ref{ssec:tails}). Taylor's formula then gives Theorem~\ref{thm:A} (Section~\ref{ssec:proofA}).
Throughout, $d:=n-1$, and $(a,b)\in\Hn$ is fixed.

\subsection{The Berezin measure}\label{ssec:measure}
\WN{Lem.~\ref{WN-lem:Wstructure}, \ref{WN-lem:cumulants}; Prop.~\ref{WN-prop:symB}(i); Cor.~\ref{WN-cor:reduction}(iv)}%
\begin{lemma}\label{lem:Wstructure}
For fixed $y>0$, the Fourier transform of $x\mapsto R_\alpha(x+a,y;a,b)$ is
\[
  M_y(\xi)=e^{G_y(|\xi|)},\qquad G_y(r):=-(b+y)\,r-\log\rt_\alpha(r),
\]
with $M_y(\xi)=0$ where $\rt_\alpha(|\xi|)=\infty$. Consequently:
\begin{enumerate}
  \item[(i)] $W_{a,b}$ is invariant under the maps $(x,y)\mapsto(a+U(x-a),y)$, $U\in O(d)$;
  \item[(ii)] for $r$ in the interior of the interval where $\rt_\alpha<\infty$ (under {\rm(H1)}, for
        $r>\alpha L/2$), $G_y'(r)=2\kappa_1(r)-b-y$ and $G_y^{(j)}(r)=-(-2)^j\kappa_j(r)$ for $j\ge2$;
  \item[(iii)] for every measurable set $E\subset(0,\infty)^2$,
        \[
          (2\pi)^{-d}\int_0^\infty\rho(y)^\alpha\int_{\{\xi:(y,|\xi|)\in E\}}M_y(\xi)^2\dd\xi\dd y=R_\alpha(b,b)\,\mu_b(E).
        \]
\end{enumerate}
\end{lemma}

\begin{proof}
The formula for $M_y$ is \eqref{eq:kernel}. Since $M_y$ is radial, $R_\alpha(a+z,y;a,b)$ depends on $|z|$ only,
which gives (i). Part (ii) follows from \eqref{eq:cumulants}. Part (iii) follows from polar coordinates,
$(2\pi)^{-d}|S^{d-1}|=C_n$, the definition \eqref{eq:mu} of $\mu_b$, and $R_\alpha(b,b)=C_nN_\alpha[1](b)$
(Proposition~\ref{prop:ratio}).
\end{proof}

The restriction to the interior in (ii) is needed: at an endpoint, $\rt_\alpha$ may be finite while
$\kappa_1=\infty$, for instance for $\rho(y)=e^y/(1+y)$, $\alpha=2$ and $r=1$. By
Lemma~\ref{lem:Wstructure}(i), only rotation averages of a symbol matter, and they are given by Pizzetti's formula. We use it in
the following exact form for homogeneous polynomials; this is essentially \cite[(23)]{Jahn2013}, where the horizontal dimension $d$ is denoted by $n$.

\begin{lemma}[Pizzetti]\label{lem:pizzetti}
Let $P$ be a homogeneous polynomial of degree $j$ on $\R^d$, and $\mathrm dU$ the normalized Haar measure on
$O(d)$. Then $\int_{O(d)}P(Uz)\dd U=0$ if $j$ is odd, and
\[
  \int_{O(d)}P(Uz)\dd U=\frac{\Delta^kP}{4^k\,k!\,(d/2)_k}\,|z|^{2k}\qquad\text{if } j=2k,
\]
where $\Delta^kP$ is a constant and $(\cdot)_k$ is the Pochhammer symbol.
\end{lemma}

\begin{proof}
The average is a rotation-invariant homogeneous polynomial of degree $j$, hence $0$ for odd $j$ and
$c|z|^{2k}$ for $j=2k$. Since $\Delta$ commutes with rotations, $\Delta^k$ of the average is the average of
$\Delta^kP$, that is, $\Delta^kP$. Finally $\Delta|z|^{2i}=2i(2i+d-2)|z|^{2i-2}$, so
$\Delta^k|z|^{2k}=\prod_{i=1}^k2i(2i+d-2)=4^k\,k!\,(d/2)_k$.
\end{proof}

Moments in $x-a$ are $\xi$-derivatives of $M_y$. For $i\ge0$ put $D^{2i}:=\Delta_\xi^i$ and
$D^{2i+1}:=\nabla_\xi\Delta_\xi^i$. On the interior of the set where $\xi\ne0$ and $\rt_\alpha(|\xi|)<\infty$ (under {\rm(H1)}, the set where
$|\xi|>\alpha L/2$), $M_y$ is
smooth; with $r=|\xi|$, $D^kM_y/M_y$ is a polynomial in $G_y'(r),\dots,G_y^{(k)}(r)$ and $1/r$ for even $k$, and
such a polynomial times the unit vector $\xi/r$ for odd $k$. In both cases $|D^kM_y|^2/M_y^2$ is radial and a
polynomial in these quantities; we write
\begin{equation}\label{eq:Pik}
  \Pi_k(r,y):=\frac{|D^kM_y|^2}{M_y^2}\Big|_{|\xi|=r},\qquad
  \Pi_0=1,\quad\Pi_1=G_y'^2,\quad\Pi_2=\Big(G_y''+G_y'^2+\frac{d-1}{r}\,G_y'\Big)^2 .
\end{equation}
\WN{Prop.~\ref{WN-prop:momentrep} and the text before it}%
Up to a constant factor of modulus one, $D^kM_y$ is the Fourier transform, in the sense of distributions, of
$|z|^kR_\alpha(a+z,y;a,b)$ if $k$ is even, and of $z|z|^{k-1}R_\alpha(a+z,y;a,b)$ if $k$ is odd. So by Plancherel's theorem
\[
  \int_{\R^{d}}|x-a|^{2k}R_\alpha(x,y;a,b)^2\dd x=(2\pi)^{-d}\int_{\R^d}|D^kM_y|^2\dd\xi\qquad\text{whenever }D^kM_y\in L^2.
\]
Global moments of $W_{a,b}$ need not be finite.%
\WN{Rem.~\ref{WN-rem:heavytails}}
If $\rho$ is bounded, then, since $\rho(y)\to\sup\rho$ as $y\to\infty$, we have
$\rt_\alpha(r)\sim(\sup\rho)^\alpha/(2r)$ as $r\downarrow0$, and the mean $\kappa_1(r)$ of $\nu_r$ satisfies
$\kappa_1(r)\sim1/(2r)$; so $p_b(r)\ge c\,r^{n-1}$ near $0$, with $c>0$ depending on $\alpha$. By
Proposition~\ref{prop:ratio}, \eqref{eq:mu}, monotone convergence and Jensen's inequality,
\[
  \int_{\Hn}|y-b|^n\dd W_{a,b}\ge\int_0^\infty\big(\kappa_1(r)-b\big)_+^n\,p_b(r)\dd r=\infty
\]
for every $\alpha>0$, since the last integrand is at least a constant multiple of $1/r$ near $0$. Moreover, $M_y$ is not
smooth at low frequencies. We therefore work with local moments
and cut off the low frequencies.

\subsection{Tail estimates and local moments}\label{ssec:tails}
\WN{Sect.~\ref{WN-sec:tails}; Lem.~\ref{WN-lem:split}; Thm.~\ref{WN-thm:Tinf}; Rem.~\ref{WN-rem:heavytails}}%
In this subsection $\rho$ satisfies (H1), and (H2) at $b$; $\delta,\tau>0$ are small, and constants may
depend on them. Put
\[
  U_\delta:=\{(x,y):|x-a|<\delta,\ |y-b|<\delta\},\qquad
  \mathrm{loc}:=\{(y,s):|s-s_b|<\tau,\ |y-b|<\delta\}\quad(r=\alpha s).
\]

\emph{Frequency split.} Fix $\varepsilon'>0$ with $\sigma_2:=L/2+2\varepsilon'<s_b-\tau$, and put
$\sigma_1:=L/2+\varepsilon'$. Let $\chi_0\in C^\infty(\R)$ with $0\le\chi_0\le1$, $\chi_0=1$ on $(-\infty,1]$ and
$\chi_0=0$ on $[2,\infty)$, and $\chi_\alpha(\xi):=\chi_0\big((|\xi|/\alpha-L/2)/\varepsilon'\big)$. Split
$M_y=M_y\chi_\alpha+M_y(1-\chi_\alpha)=:M_y^{\rm low}+M_y^{\rm high}$, and let $R^{\rm low}$, $R^{\rm high}$ be
the corresponding functions of $x$, so that $R_\alpha(\cdot,y;a,b)=R^{\rm low}+R^{\rm high}$. Then
$M_y^{\rm low}$ is supported in $|\xi|\le\alpha\sigma_2$, which contains all points where $M_y$ is not smooth,
and $M_y^{\rm high}$ in $|\xi|\ge\alpha\sigma_1$; the derivatives of $\chi_\alpha$ are $O(\alpha^{-j})$. Below,
\emph{relative} means relative to
$R_\alpha(b,b)=\int_0^\infty\rho(y)^\alpha\int R_\alpha(x,y;a,b)^2\dd x\dd y$.

\begin{lemma}\label{lem:split}\leavevmode
\begin{enumerate}
  \item[(a)] $\int\rho(y)^\alpha\int|R^{\rm low}|^2\dd x\dd y=O(e^{-\eta\alpha})$ relative.
  \item[(b)] On $\{|\xi|\ge\alpha\sigma_1,\ |y-b|<\delta\}$, $|\partial^\beta M_y(\xi)|\le C_\beta M_y(\xi)$ for every
        multi-index $\beta$.
  \item[(c)] On $\mathrm{loc}$, with $|\xi|=\alpha s$,
        \[
          |\partial^\beta M_y|\le C_\beta\,M_y\sum_{i=0}^{|\beta|}|G_y'|^{\,i}\,\alpha^{-(|\beta|-i)/2},
          \qquad |G_y'|\le C\big(|s-s_b|+|y-b|+\alpha^{-1}\big).
        \]
  \item[(d)] For all $k,m\in\N_0$,
        $\int_{|y-b|<\delta}|y-b|^m\rho(y)^\alpha\int|x-a|^{2k}|R^{\rm high}|^2\dd x\dd y=O(\alpha^{-k-m/2})$
        relative.
\end{enumerate}
\end{lemma}

\begin{proof}
(a) By Plancherel's theorem and Lemma~\ref{lem:Wstructure}(iii), the quantity is, relative to $R_\alpha(b,b)$, at most
$\mu_b(\{s\le\sigma_2\})$. This is $O(e^{-\eta\alpha})$ by Lemma~\ref{lem:localize}(iii), since $\sigma_2<s_b-\tau$.

(b) Write $r=|\xi|$. Since $\partial^\nu r$ is homogeneous of degree $1-|\nu|$, the chain rule shows that
$\partial^\beta M_y/M_y$ is a finite sum of terms
\[
  \omega(\xi/r)\,r^{-q}\prod_{j\ge1}\big(G_y^{(j)}(r)\big)^{m_j},\qquad q=|\beta|-\sum_{j\ge1}j\,m_j\ge0,
\]
with $\omega$ bounded on the unit sphere. Since cumulants are polynomials in moments,
Lemma~\ref{lem:inner}(b) shows that the $\kappa_j(\alpha s)$ are bounded for $s\ge\sigma_1$ and $\alpha\ge1$; with
Lemma~\ref{lem:Wstructure}(ii), the $G_y^{(j)}$ are therefore bounded for $s\ge\sigma_1$ and $|y-b|<\delta$; and
$r^{-q}\le(\alpha\sigma_1)^{-q}\le\sigma_1^{-q}$.

(c) Take a term as in (b), and put $i:=m_1$, so that $|\beta|=q+i+\sum_{j\ge2}j\,m_j$. On loc,
$G_y^{(j)}=O(\alpha^{1-j})=O(\alpha^{-j/2})$ for $j\ge2$ by \eqref{eq:kappa}, and $r^{-q}=O(\alpha^{-q})$. Since
$q+\sum_{j\ge2}j\,m_j/2\ge(|\beta|-i)/2$, the term is $O\big(|G_y'|^{\,i}\alpha^{-(|\beta|-i)/2}\big)$. Moreover $G_y'=2(\kappa_1-u_s)+2(u_s-b)-(y-b)$, with
$\kappa_1(\alpha s)-u_s=O(\alpha^{-1})$ by \eqref{eq:kappa} and $|u_s-b|\le C|s-s_b|$ by \eqref{eq:Lambda}.

(d) By (b) and Lemma~\ref{lem:rtbound}, $M_y^{\rm high}$ and its derivatives decay exponentially in $|\xi|$ for
$|y-b|<\delta$, so Plancherel's theorem applies in the classical sense, and the left-hand side is
\[
  (2\pi)^{-d}\int_{|y-b|<\delta}|y-b|^m\rho(y)^\alpha\int_{\R^d}|D^kM_y^{\rm high}|^2\dd\xi\dd y .
\]
On the annulus
$\alpha\sigma_1\le|\xi|\le\alpha\sigma_2$, and on $\{|\xi|\ge\alpha\sigma_2\}$ outside loc, (b) and Leibniz's rule give
$|D^kM_y^{\rm high}|^2\le CM_y^2$, and $|y-b|^m\le\delta^m$. Integrating both sides against the same weight
$\rho(y)^\alpha$ and using Lemma~\ref{lem:Wstructure}(iii) and Lemma~\ref{lem:localize}(iii), we see that these parts are
$O(e^{-\eta\alpha})$ relative. On loc, (c) gives $|D^kM_y|^2\le CM_y^2\sum_i|G_y'|^{2i}\alpha^{-(k-i)}$,
so by Lemma~\ref{lem:Wstructure}(iii) it remains to show that
$\mathbb E_{\mu_b}\big[|G_y'|^{2i}|y-b|^m\mathbf 1_{\rm loc}\big]=O(\alpha^{-i-m/2})$. By \eqref{eq:mu},
Proposition~\ref{prop:stirling} and the proof of Theorem~\ref{thm:D} in Section~\ref{sec:diagonal}, the
density of $\mu_b$ in $(y,s)$ is at most $C\alpha\,e^{\alpha(F(y,s)+\ell(b))}$ on loc, and
$F(y,s)+\ell(b)\le-c\big(|y-b|^2+|s-s_b|^2\big)$ there by Lemma~\ref{lem:phase}(ii). With the bound on $G_y'$
in (c), the claim follows by Gaussian scaling.
\end{proof}

\begin{theorem}\label{thm:tails}
Assume {\rm(H1)}, and {\rm(H2)} at $b$, and let $\delta,\tau>0$ be small. Then:
\begin{enumerate}
  \item[(i)] $W_{a,b}(\Hn\setminus U_\delta)=O(\alpha^{-N})$ for every $N$;
  \item[(ii)] for all $k,m\in\N_0$, $\int_{U_\delta}|x-a|^{2k}|y-b|^m\dd W_{a,b}=O(\alpha^{-k-m/2})$;
  \item[(iii)] for all $k,m\in\N_0$,
        \[
          \int_{U_\delta}|x-a|^{2k}(y-b)^m\dd W_{a,b}
          =\mathbb E_{\mu_b}\big[(y-b)^m\,\Pi_k(r,y)\,\mathbf 1_{\rm loc}\big]+O(\alpha^{-N})
        \]
        for every $N$, and the right-hand side has a full asymptotic expansion in integer powers of
        $\alpha^{-1}$, which does not depend on $\delta$ and $\tau$ and has no terms $\alpha^{-j}$ with
        $j<\lceil(2k+m)/2\rceil$.
\end{enumerate}
\end{theorem}

\begin{proof}
(i) Since the $y$-marginals of $W_{a,b}$ and $\mu_b$ coincide, $W_{a,b}(\{|y-b|\ge\delta\})=O(e^{-\eta\alpha})$ by
Lemma~\ref{lem:localize}(iii). On $\{|y-b|<\delta,\ |x-a|\ge\delta\}$ use
$R_\alpha^2\le2|R^{\rm low}|^2+2|R^{\rm high}|^2$, Lemma~\ref{lem:split}(a), and Chebyshev's inequality
$\int_{|x-a|\ge\delta}|R^{\rm high}|^2\le\delta^{-2j}\int|x-a|^{2j}|R^{\rm high}|^2$ with
Lemma~\ref{lem:split}(d) for $m=0$ and arbitrary $j$.

(iii) \emph{Step 1: reduction to $R^{\rm high}$.} For $|y-b|<\delta$ write $R_\alpha^2=|R^{\rm high}|^2+R^{\rm low}(2R^{\rm high}+R^{\rm low})$. On
$U_\delta$ the weight $|x-a|^{2k}|y-b|^m$ is at most $\delta^{2k+m}$, so by Cauchy--Schwarz and
Lemma~\ref{lem:split}(a) the second term contributes $O(e^{-\eta\alpha/2})$. In the first term, the integral
over $|x-a|\ge\delta$ is $O(\alpha^{-N})$ for every $N$, by Lemma~\ref{lem:split}(d), since
$|x-a|^{2k}\le\delta^{-2j}|x-a|^{2(k+j)}$ there for every $j$. So we may integrate over all $x$; only moments of
$R^{\rm high}$ are used, never global moments of the kernel itself.

\emph{Step 2: Plancherel's theorem.} It gives $\int|x-a|^{2k}|R^{\rm high}|^2\dd x=(2\pi)^{-d}\int|D^kM_y^{\rm high}|^2\dd\xi$. On $|\xi|\ge\alpha\sigma_2$ we have
$M^{\rm high}_y=M_y$ and $|D^kM_y|^2=\Pi_kM_y^2$, while the annulus $\alpha\sigma_1\le|\xi|\le\alpha\sigma_2$
contributes $O(e^{-\eta\alpha})$ relative, by Lemma~\ref{lem:split}(b) and Lemma~\ref{lem:localize}(iii).
Integrating against $(y-b)^m\rho(y)^\alpha$ over $|y-b|<\delta$, dividing by $R_\alpha(b,b)$, and using
Lemma~\ref{lem:Wstructure}(iii), we obtain $\mathbb E_{\mu_b}[(y-b)^m\Pi_k\mathbf 1_{\{|y-b|<\delta,\ s\ge\sigma_2\}}]$;
restricting to loc costs $O(e^{-\eta\alpha})$, by Lemma~\ref{lem:split}(b) and Lemma~\ref{lem:localize}(iii).

\emph{Step 3: the expansion.} On loc, as explained before Lemma~\ref{lem:phase}, the density of $\mu_b$ in $(y,s)$ is
$\alpha e^{\alpha(F(y,s)+\ell(b))}$ times a smooth amplitude with an expansion in powers of $\alpha^{-1}$
(Proposition~\ref{prop:stirling} and Section~\ref{sec:diagonal}); and by Lemma~\ref{lem:Wstructure}(ii) and \eqref{eq:kappa}, $\Pi_k$ is a
polynomial in $y-b$, $1/(\alpha s)$ and quantities with expansions in powers of $\alpha^{-1}$ whose
coefficients are smooth in $s$. Laplace's method at the non-degenerate maximum $(b,s_b)$ of $F$
(Lemma~\ref{lem:phase}(ii)) gives an expansion in integer powers of $\alpha^{-1}$, since the odd Gaussian
moments vanish. It does not depend on $\delta$ and $\tau$, because changing them changes the integral by
$O(e^{-\eta\alpha})$, and it has no terms $\alpha^{-j}$ with $j<\lceil(2k+m)/2\rceil$, since the right-hand side
is $O(\alpha^{-k-m/2})$ by Lemma~\ref{lem:split}(c) and the proof of Lemma~\ref{lem:split}(d).

(ii) follows from Lemma~\ref{lem:split}(d) and the estimate for the terms with $R^{\rm low}$ in (iii).
\end{proof}

\subsection{The expansion and its coefficients}\label{ssec:proofA}
\WN{Sect.~\ref{WN-sec:procedure}; Cor.~\ref{WN-cor:full}; Sect.~\ref{WN-sec:Rjconstraints}}%
Let $\mathcal M_{k,m}(\alpha)$ denote the asymptotic series of the local moment
$\int_{U_\delta}|x-a|^{2k}(y-b)^m\dd W_{a,b}$ given by Theorem~\ref{thm:tails}(iii), and define
\begin{equation}\label{eq:cjkm}
  c_{jkm}(b):=\frac{[\alpha^{-j}]\,\mathcal M_{k,m}(\alpha)}{4^k\,k!\,(d/2)_k\,m!},
\end{equation}
where $[\alpha^{-j}]$ denotes the coefficient of $\alpha^{-j}$. Since $\mathcal M_{k,m}$ has no terms
$\alpha^{-j}$ with $j<\lceil(2k+m)/2\rceil$, $c_{jkm}=0$ unless $2k+m\le2j$.

\begin{proof}[Proof of Theorem~\ref{thm:A}]
Let $N\ge0$, let $f\in L^\infty(\Hn)$ be $C^{2N+2}$ near $(a,b)$, and write $X=(x-a,y-b)$. On $U_\delta$, Taylor's
formula gives $f=T+O(|X|^{2N+2})$, where $T$ is the Taylor polynomial of $f$ at $(a,b)$ of degree $2N+1$. The
complement of $U_\delta$ contributes $O(\alpha^{-N-1})\|f\|_\infty$, by Theorem~\ref{thm:tails}(i), and the
remainder contributes $O(\alpha^{-N-1})$, by Theorem~\ref{thm:tails}(ii) with $(k,m)=(N+1,0)$ and
$(0,2N+2)$. Since $U_\delta$ and $W_{a,b}$ are invariant under rotations of $x$ about $a$
(Lemma~\ref{lem:Wstructure}(i)), we may replace $T$ by its rotation average. For fixed $m$, the part of $T$ of
degree $j$ in $x-a$ and degree $m$ in $y-b$ is a homogeneous polynomial in $x-a$ whose $\Delta^k$, for $j=2k$, is
$\Delta_x^k\partial_y^mf(a,b)/m!$ times $(y-b)^m$. By Lemma~\ref{lem:pizzetti}, the rotation average of $T$ is
therefore
\[
  \sum_{2k+m\le2N+1}\frac{\Delta_x^k\partial_y^mf(a,b)}{4^k\,k!\,(d/2)_k\,m!}\,|x-a|^{2k}(y-b)^m .
\]
Integrating over $U_\delta$ against $W_{a,b}$ and using Theorem~\ref{thm:tails}(iii), the terms with
$2k+m\ge2N+1$ are $O(\alpha^{-N-1})$, and the others give
$\sum_{j=0}^N\alpha^{-j}\sum_{k,m}c_{jkm}(b)\,\Delta_x^k\partial_y^mf(a,b)+O(\alpha^{-N-1})$, with $c_{jkm}$ as in
\eqref{eq:cjkm}. This is the expansion of Theorem~\ref{thm:A}, with $Q_j=\sum_{2k+m\le2j}c_{jkm}(b)\Delta_x^k\partial_y^m$.
(The degree $2N+1$ is used because the terms of odd degree $2N+1$ are $O(\alpha^{-N-1})$ by
Theorem~\ref{thm:tails}(iii), whereas a remainder $O(|X|^{2N+1})$ would only give $O(\alpha^{-N-1/2})$.)

Since $\mathcal M_{0,0}=W_{a,b}(U_\delta)=1+O(\alpha^{-N})$ for every $N$, we get $c_{000}=1$ and $c_{j00}=0$
for $j\ge1$; and $c_{0km}=0$ for $(k,m)\ne(0,0)$, so $Q_0=I$. Finally, by Laplace's method the coefficients of
the expansion in Theorem~\ref{thm:tails}(iii) are given by universal formulas in finitely many derivatives
at $(b,s_b)$ of the phase $F$, of the amplitude, and of the expansions \eqref{eq:stirling} and \eqref{eq:kappa}.
By \eqref{eq:Lambda}, these are expressions in finitely many derivatives of $\ell$ at $b$, divided by powers of
$\ell'(b)$ and $\ell''(b)$; the same holds for the expansion of $N_\alpha[1](b)$ in Section~\ref{sec:diagonal}.
Hence $c_{jkm}(b)=F_{jkm}\big(\ell'(b),\dots,\ell^{(M_j)}(b)\big)$, with $F_{jkm}$ and $M_j$ depending only on
$n$, $j$, $k$ and $m$.
\end{proof}

\emph{The procedure.} The proof computes $Q_j$ in four finite steps:
\begin{enumerate}
  \item expand $\log J_\alpha(s)=\log\rt_\alpha(\alpha s)-\alpha\Lambda(s)-\frac12\log\big(2\pi/(\alpha|\ell''(u_s)|)\big)$ and
        the cumulants $\kappa_i(\alpha s)$ in powers of $\alpha^{-1}$ (Proposition~\ref{prop:stirling} and
        \eqref{eq:cumulants}); the coefficients are polynomials in $u_s$ and the derivatives of $\ell$ at $u_s$,
        divided by powers of $\ell''(u_s)$;
  \item express $\Pi_k$ through Lemma~\ref{lem:Wstructure}(ii), and the conditional moments of $y-b$ given
        $r$ through the cumulants of $\nu_r$;
  \item expand the $s$-marginal of $\mu_b$, restricted to $|s-s_b|<\tau$, with density proportional to
        $\phi_\alpha$, by Laplace's method at
        $s_b$, as in Section~\ref{sec:diagonal};
  \item combine these into the expansions of the $\mathcal M_{k,m}$ with $2k+m\le2j$, and read off the
        $c_{jkm}$ from \eqref{eq:cjkm}.
\end{enumerate}
For $j=1$ this is done by hand in Section~\ref{sec:Q1Q2}; for $j=2$ we use there the scheme of
Section~\ref{sec:diagonal}.

\begin{remark}\label{rem:homog}
\WN{Sect.~\ref{WN-sec:Rjconstraints}(c),(d)}%
The coefficients have two symmetries, which serve as checks. Since the weights $(\rho^\lambda)^\alpha$ and
$\rho^{\lambda\alpha}$ coincide, $Q_j$ for $\rho^\lambda$ is $\lambda^{-j}$ times $Q_j$ for $\rho$; so $F_{jkm}$ is
homogeneous of degree $-j$. The dilation $h\mapsto t^{n/2}h(t\,\cdot)$ maps the space for $\rho^\alpha$ unitarily
onto the space for $\rho(t\,\cdot)^\alpha$; it follows that
$F_{jkm}(tv_1,t^2v_2,t^3v_3,\dots)=t^{-(2k+m)}F_{jkm}(v_1,v_2,\dots)$. In other words, counting $\ell^{(i)}$
as length$^{-i}$, the coefficient $c_{jkm}$ has dimension length$^{2k+m}$.
\end{remark}

\section{Computation of \texorpdfstring{$Q_1$ and $Q_2$}{Q1 and Q2}}\label{sec:Q1Q2}

In this section we prove Theorem~\ref{thm:C}. By Theorem~\ref{thm:A} and \eqref{eq:cjkm}, $Q_1$ and $Q_2$ are
determined by the expansions of the local moments $\mathcal M_{k,m}$ with $2k+m\le4$, up to order
$\alpha^{-2}$. By Theorem~\ref{thm:tails}(iii), $\mathcal M_{0,0}=1$ and the $\mathcal M_{k,m}$ with
$2k+m\in\{3,4\}$ have no terms of order below $\alpha^{-2}$. We use the notation of Sections~\ref{sec:prelim}
and~\ref{sec:proofA}; in particular $d=n-1$.

\subsection{Proof of Theorem C}\label{ssec:proofC}
\WN{Prop.~\ref{WN-prop:moments}; Thm.~\ref{WN-thm:R1}, \ref{WN-thm:R2}; Prop.~\ref{WN-prop:xyidentity}; Rem.~\ref{WN-rem:structural}; Ex.~\ref{WN-ex:fourth}}%
\emph{Conditioning on the frequency.} Let $P_\alpha$ be the $s$-marginal of $\mu_b$, whose density is proportional
to $\phi_\alpha$ (Section~\ref{ssec:localization}). The asymptotic series of the local moments do not depend on
$\delta$ and $\tau$ (Theorem~\ref{thm:tails}(iii)); by \eqref{eq:Lambda} we may take $\tau\le\tau_0$ so small that $|u_s-b|<\delta/2$ for
$|s-s_b|<\tau$. Put
\[
  \mathbb E_\tau[H]:=\int_{|s-s_b|<\tau}H(s)\dd P_\alpha(s).
\]
Under $\mu_b$, the law of $y$ given $r=\alpha s$ is $\nu_{\alpha s}$, with mean $\kappa_1(\alpha s)$ and variance
$\kappa_2(\alpha s)$ (Section~\ref{ssec:inner}). For $|s-s_b|<\tau$, the integrand $(y-b)^m\Pi_k$ of
Theorem~\ref{thm:tails}(iii) is a polynomial in $y$ whose coefficients are bounded uniformly in $s$ and
$\alpha\ge1$, by Lemma~\ref{lem:Wstructure}(ii), \eqref{eq:kappa}, and since $1/(\alpha s)\le1/(s_b-\tau)$. Since
$\{|y-b|\ge\delta\}\subset\{|y-u_s|\ge\delta/2\}$, the Cauchy--Schwarz inequality, Lemma~\ref{lem:localize}(ii) and
the moment bounds of Lemma~\ref{lem:inner}(b) show that removing the cutoff $|y-b|<\delta$ changes its
conditional expectation by $O(e^{-\eta\alpha/2})$, uniformly in $s$. With Theorem~\ref{thm:tails}(iii),
\[
  \mathcal M_{k,m}=\mathbb E_\tau\Big[\mathbb E_{\nu_{\alpha s}}\big[(y-b)^m\,\Pi_k\big]\Big]
  \qquad\text{as asymptotic series.}
\]
Dividing by $P_\alpha(\{|s-s_b|<\tau\})=1-O(e^{-\eta\alpha})$ (Lemma~\ref{lem:localize}(iii)) changes no
coefficient, so $\mathbb E_\tau$ may be expanded by Laplace's method as in Section~\ref{sec:diagonal}. The
restriction to $|s-s_b|<\tau$ cannot be dropped: $u_s$ is defined only there, and over all frequencies the
integrals may diverge. For bounded $\rho$ and $n=2$, for instance,
$\int\big(\kappa_2+(\kappa_1-b)^2\big)(\alpha s)\dd P_\alpha(s)=\int(y-b)^2\dd W_{a,b}=\infty$
(Section~\ref{ssec:measure}).

By Lemma~\ref{lem:Wstructure}(ii),
\[
  G_y'=2\kappa_1-b-y=(\kappa_1-y)+(\kappa_1-b),\qquad y-b=(y-\kappa_1)+(\kappa_1-b),
\]
and the conditional cross terms vanish. Hence, as asymptotic series,
\begin{equation}\label{eq:M10}
  \mathcal M_{1,0}=\mathcal M_{0,2}=\mathbb E_\tau\big[\kappa_2(\alpha s)\big]+\mathbb E_\tau\big[(\kappa_1(\alpha s)-b)^2\big].
\end{equation}
This identity is the source of the factor $1/(n-1)$ in
$Q_1$: by \eqref{eq:cjkm}, $c_{j10}=c_{j02}/(n-1)$ for every $j$.

\emph{Order $\alpha^{-1}$.} As in Section~\ref{sec:diagonal}, on the band $|s-s_b|<\tau$ the frequency law
$P_\alpha$ has density proportional to $g(s)J_\alpha(s)^{-1}e^{-\alpha\Phi(s)}$. At $s_b$ we have $g'/g=2(n-2)/\ell_1+\ell_3/\ell_2^2$,
$\Phi''=-4/\ell_2$ and $\Phi'''=8\ell_3/\ell_2^3$, and Laplace's method gives
\[
\begin{gathered}
  \mathbb E_\tau[(s-s_b)^2]=-\frac{\ell_2}{4\alpha}+O(\alpha^{-2}),\\
  \mathbb E_\tau[s-s_b]=\frac1\alpha\Big(\frac{g'}{g\,\Phi''}-\frac{\Phi'''}{2\Phi''^2}\Big)+O(\alpha^{-2})
  =-\frac1\alpha\Big(\frac{(n-2)\,\ell_2}{2\ell_1}+\frac{\ell_3}{2\ell_2}\Big)+O(\alpha^{-2}).
\end{gathered}
\]
By \eqref{eq:Lambda}, $u_s-b=\frac{2}{\ell_2}(s-s_b)-\frac{2\ell_3}{\ell_2^3}(s-s_b)^2+O(|s-s_b|^3)$, so
$\mathbb E_\tau[u_s-b]=-\alpha^{-1}{\big((n-2)/\ell_1+\ell_3/(2\ell_2^2)\big)}+O(\alpha^{-2})$; the remainder
$O(|s-s_b|^3)$ alone would give only $O(\alpha^{-3/2})$, but $\mathbb E_\tau[u_s-b]$ has an expansion in integer powers
of $\alpha^{-1}$ (Laplace's method with a smooth amplitude). With \eqref{eq:kappa}, the
terms in $\ell_3$ cancel:
\[
  \mathcal M_{0,1}=\mathbb E_\tau\big[\kappa_1(\alpha s)-b\big]=-\frac{n-2}{\ell_1}\,\alpha^{-1}+O(\alpha^{-2}).
\]
By \eqref{eq:M10} and \eqref{eq:kappa},
\[
  \mathcal M_{0,2}=\mathcal M_{1,0}=\Big(-\frac1{\ell_2}+\frac4{\ell_2^2}\cdot\Big(-\frac{\ell_2}4\Big)\Big)\alpha^{-1}+O(\alpha^{-2})
  =-\frac2{\ell_2}\,\alpha^{-1}+O(\alpha^{-2}).
\]
By \eqref{eq:cjkm}, $c_{101}=-(n-2)/\ell_1$, $c_{102}=-1/\ell_2$ and
$c_{110}=-1/\big((n-1)\ell_2\big)$, which is \eqref{eq:Q1}.

\emph{Order $\alpha^{-2}$.}\WN{Sect.~\ref{WN-sec:recurrence}} We use the scheme of Section~\ref{sec:diagonal}, with the same
$t$, $h$, $x$, $z$, $W$, $R$, $V$ and $D_0$. By the homogeneity and scaling in Remark~\ref{rem:homog}, $c_{jkm}$ is
$\theta^jt^{2k+m}$ times its value for the normalized jet, so let again $\ell_1=1$ and $\ell_2=-1$. Given $s$, the variable
$x$ has density proportional to $e^{-(x+z)^2/2}W$; so the mean and the variance of $y$ are $b+hm_x$ and $h^2v_x$, with
$m_x:=R\,\mathbb E_x[xW]$ and $v_x:=R\,\mathbb E_x[x^2W]-m_x^2$. With $r=\alpha s$ and $d-1=p$,
Lemma~\ref{lem:Wstructure}(ii) and \eqref{eq:Pik} give $G_y'=G:=h(2m_x-x)$, $\Pi_0=1$, $\Pi_1=G^2$ and
\[
  \Pi_2=\Big(G^2-4h^2v_x+\frac{2ph^2}{1+hz}\,G\Big)^2 .
\]
The joint density of $(x,z)$ is proportional to $V\,R^2\,W\,e^{-(x+z)^2/2-z^2/2}$, one factor $R$ coming from the
frequency marginal and one from the conditional normalization. Hence, modulo $h^5$,
\[
  \mathcal M_{k,m}=D_0^{-1}\,\mathbb E_z\Big[V R^2\,\mathbb E_x\big[W\,\Pi_k\,(hx)^m\big]\Big].
\]
The justification is that of Section~\ref{sec:diagonal}: the local moments have expansions in integer powers of
$\alpha^{-1}$ (Theorem~\ref{thm:tails}(iii)), so an error $O(h^5)$ suffices; they involve only $|y-b|<\delta$ and
$|s-s_b|<\tau$; and in the box $m_x$ and $v_x$ have errors of the same type as $R$.
The evaluation, again carried out using a computer algebra system, gives, after undoing the normalization and up to
$O(\alpha^{-3})$,
\begin{align*}
  \mathcal M_{0,1}&=-\tfrac{n-2}{\ell_1}\,\alpha^{-1}+c_{201}\,\alpha^{-2}, &
  \mathcal M_{0,2}&=\mathcal M_{1,0}=-\tfrac{2}{\ell_2}\,\alpha^{-1}+2c_{202}\,\alpha^{-2},\\
  \mathcal M_{0,3}&=6c_{203}\,\alpha^{-2}, & \mathcal M_{1,1}&=2c_{203}\,\alpha^{-2},\\
  \mathcal M_{0,4}&=12\,\ell_2^{-2}\,\alpha^{-2}, & \mathcal M_{1,2}&=4\,\ell_2^{-2}\,\alpha^{-2},\qquad
  \mathcal M_{2,0}=12\,\ell_2^{-2}\,\alpha^{-2},
\end{align*}
with $c_{201},\dots,c_{204}$ as in Theorem~\ref{thm:C}. By \eqref{eq:cjkm} this gives \eqref{eq:Q2}.

Under the hypotheses of Theorem~\ref{thm:B} the operators are the same, by Theorem~\ref{thm:B}. \qed

\begin{remark}[A direct check of $c_{201}$]\label{rem:drift}
\WN{Rem.~\ref{WN-rem:R2checks}(5)}%
With $r=\alpha s$, \eqref{eq:cumulants} gives $\partial_s\log\phi_\alpha=\alpha\big((n-2)/r+2(\kappa_1(r)-b)\big)$ on the band
$|s-s_b|<\tau$. Let $\chi$ be smooth, supported in the band and equal to $1$ near $s_b$. Then
$\int\chi\,\partial_s\phi_\alpha\dd s=-\int\chi'\phi_\alpha\dd s$, which is exponentially small relative to $\int\phi_\alpha\dd s$
by Lemma~\ref{lem:localize}(i). Since $\mathcal M_{0,1}=\mathbb E_\tau[\kappa_1(\alpha s)-b]$, it follows that, as asymptotic
series,
\[
  \mathcal M_{0,1}=-\frac{n-2}{2\alpha}\,\mathbb E_\tau\big[s^{-1}\big],\qquad
  \mathbb E_\tau\big[s^{-1}\big]=\frac2{\ell_1}+\frac2\alpha\Big(\frac{(n-3)\,\ell_2}{\ell_1^3}+\frac{\ell_3}{\ell_1^2\ell_2}\Big)+O(\alpha^{-2}),
\]
where the second identity follows from the two frequency moments above. This gives $c_{101}$ and $c_{201}$ by
hand, without the fourth-order calculation, and $\mathcal M_{0,1}=0$ to all orders for $n=2$, in accordance with
Theorem~\ref{thm:E}.
\end{remark}

\begin{remark}\label{rem:Q2structure}
\WN{Rem.~\ref{WN-rem:R2checks}(1),(2); Ex.~\ref{WN-ex:fourth}}%
Every $c_{2km}$ has degree $-2$ and dimension length$^{2k+m}$, as Remark~\ref{rem:homog} requires. The
coefficients $c_{21m}$ of $\Delta_x\partial_y^m$ are determined by vertical ones: $c_{210}=c_{202}/d$, by
\eqref{eq:M10}, and the computation gives $c_{211}=c_{203}/d$ and $c_{212}=2c_{204}/d$. Only $c_{220}$, the
coefficient of $\Delta_x^2$, is not determined in this way. For $d>1$ it is not the value that an isotropic Gaussian in $\R^d$ would
give: the leading term of $\mathcal M_{2,0}$ is $12/(\alpha\ell_2)^2$ for every $n$, while the isotropic value
$4(d+2)/(d\,(\alpha\ell_2)^2)$ agrees with it only for $d=1$. This reflects the fact that $M_y$ is concentrated
on the thin shell $|\xi|\approx\alpha s_b$. In particular, for $d>1$, $Q_2\ne\frac12Q_1^2$ already in the
coefficient of $\Delta_x^2$.
\end{remark}

\subsection{The weight \texorpdfstring{$\rho=y$}{rho=y}}\label{ssec:rhoy}
\WN{Sect.~\ref{WN-sec:ex-y}; Rem.~\ref{WN-rem:R2checks}(3)}%
\begin{example}\label{ex:rhoy}
For $\rho(y)=y$ at the point $b$, $\ell_k=(-1)^{k-1}(k-1)!\,b^{-k}$, so $\theta=1$ and
$(\gamma_1,\gamma_2,\gamma_3,\gamma_4)=(2,6,24,120)$ in Theorem~\ref{thm:D}. This is the weight of \cite{Jahn2013}, and everything can be checked against exact formulas.
\begin{enumerate}
  \item[(a)] \emph{The operator $Q_1$.} By \eqref{eq:Q1},
        $Q_1=\frac{b^2}{n-1}\Delta_x+(2-n)\,b\,\partial_y+b^2\partial_y^2$, which is \cite[Thm.~1]{Jahn2013}.
  \item[(b)] \emph{The operator $Q_2$.} By \eqref{eq:Q2},
        \begin{align*}
          Q_2={}&(n-1)(n-2)\,b\,\partial_y+\tfrac12(n-2)(n-7)\,b^2\partial_y^2+(4-n)\,b^3\partial_y^3
          +\tfrac12b^4\partial_y^4\\
          &+\frac{(n-2)(n-7)}{2(n-1)}\,b^2\Delta_x+\frac{4-n}{n-1}\,b^3\Delta_x\partial_y
          +\frac{b^4}{n-1}\,\Delta_x\partial_y^2+\frac{3\,b^4}{2(n-1)(n+1)}\,\Delta_x^2 .
        \end{align*}
        As far as we know this is new; \cite{Jahn2013} computes only $Q_1$. Here the moments
        are explicit: under $\mu_b$, given $r$, $y$ has the Gamma distribution with shape $\alpha+1$ and rate $2r$,
        and $r$ has the Gamma distribution with shape $\alpha+n$ and rate $2b$. So the expectations
        $\mathbb E_{\mu_b}[(y-b)^m\Pi_k]$ are explicit. Fixed moments of $y$ and of $\alpha/r$ are bounded uniformly
        for large $\alpha$, by ratios of Gamma functions; so by the Cauchy--Schwarz inequality and
        Lemma~\ref{lem:localize}(iii) these expectations differ from the local moments $\mathcal M_{k,m}$ by
        $O(\alpha^{-\infty})$ (Theorem~\ref{thm:tails}(iii)). For instance
        $\mathbb E_{\mu_b}[y]-b=-(n-2)b/(\alpha+n-1)$, whose $\alpha^{-2}$-coefficient is $c_{201}=(n-1)(n-2)b$. All
        eight local moments $\mathcal M_{k,m}$ with $1\le2k+m\le4$ listed in Section~\ref{ssec:proofC} agree with these
        exact moments through order $\alpha^{-2}$.
  \item[(c)] \emph{Diagonal.} Here $\rt_\alpha(r)=\Gamma(\alpha+1)(2r)^{-\alpha-1}$, and \eqref{eq:diagonal} gives
        \[
          \rho(b)^\alpha R_\alpha(b,b)=K_n\,b^{-n}\,\frac{\Gamma(\alpha+n)}{\Gamma(\alpha+1)}
          =K_n\,\alpha^{n-1}b^{-n}\prod_{k=1}^{n-1}\Big(1+\frac k\alpha\Big),\qquad
          K_n=\frac{2^{3-2n}}{\pi^{(n-1)/2}\Gamma(\frac{n-1}2)} .
        \]
        So $d_1=n(n-1)/2$ and $d_2=n(n-1)(n-2)(3n-1)/24$, as \eqref{eq:d1} and \eqref{eq:d2} give.
\end{enumerate}
\end{example}

\begin{remark}[The operator $Q_2$ of {\cite[Thm.~2]{Bradik2025}}]\label{rem:Q2Bra}
\WN{Sect.~\ref{WN-sec:Bra25Q2}}%
For vertical symbols, the operator $Q_2$ printed in \cite[Thm.~2]{Bradik2025} is not correct: its Ricci term has the
wrong sign. The formula was taken from \cite[Thm.~11]{Englis2002}, which concerns weights $\varphi^k\chi$ with the factor
$\chi=\det[\partial_i\partial_{\bar j}(-\log\varphi)]$, whereas the weight on the Siegel domain in \cite{Bradik2025} is
$\varphi^\alpha$, with $\varphi=\rho(t)$ and $t=\operatorname{Im}w-|z|^2$. To compare, put, near $b$,
\[
  \mathcal L_\rho:=-\frac1{\ell''}\,\partial_y^2-\frac{n-2}{\ell'}\,\partial_y,\qquad
  \psi:=\log\big(-\tfrac14\ell''\,\ell'^{\,n-2}\big),
\]
so that $Q_1g(b)=(\mathcal L_\rho g)(b)$. Expanding $\mathcal L_\rho^2$, we see that \eqref{eq:Q2} gives
\[
  Q_2g(b)=\tfrac12(\mathcal L_\rho^2g)(b)-\frac{\psi''(b)}{2\ell_2^2}\,g''(b)-\frac{(n-2)\,\psi'(b)}{2\ell_1^2}\,g'(b).
\]
For the suitable weights of \cite{Bradik2025}, the Laplace--Beltrami operator of the Siegel domain acts on functions of $t$
as $\mathcal L_\rho$, and $\log\chi=\psi(t)$; so the formula printed there is the same, but with plus signs in the last two
terms.

An exact example confirms the minus signs. Let $\rho(y)=y$ and $g(y)=y/(b+y)$. By Example~\ref{ex:rhoy}(b), under
$\mu_b$ the variables $2ry$ and $2br$ are independent and Gamma distributed, with shapes $\alpha+1$ and $\alpha+n$ and
unit rate. So $g(y)=2ry/(2ry+2br)$ has the $\mathrm{Beta}(\alpha+1,\alpha+n)$ distribution under $W_{a,b}$
(Proposition~\ref{prop:ratio}), and
\[
  \Bharm g(a,b)=\frac{\alpha+1}{2\alpha+n+1}=\frac12-\frac{n-1}{4\alpha}+\frac{(n-1)(n+1)}{8\alpha^2}+O(\alpha^{-3}).
\]
Here $\mathcal L_\rho=y^2\partial_y^2-(n-2)y\,\partial_y$ and $\psi=-n\log y-\log4$, so the last two terms of $Q_2g(b)$ are
$-\frac n2(\mathcal L_\rho g)(b)$. Since $(\mathcal L_\rho g)(b)=-\frac{n-1}4$ and $(\mathcal L_\rho^2g)(b)=\frac{n-1}4$, we
get $Q_2g(b)=\frac{(n-1)(n+1)}8$, as we should, whereas the printed formula would give $-\frac{(n-1)^2}8$.
\end{remark}

\section{Beyond log-concavity}\label{sec:beyond}

Global log-concavity is used at several places in the proof of Theorem~\ref{thm:A}: in the bounds for the inner integral
(Lemma~\ref{lem:inner} and Proposition~\ref{prop:stirling}), in the localization (Lemmas~\ref{lem:phase}
and~\ref{lem:localize}) and, through them, in the tail estimates (Lemma~\ref{lem:split} and Theorem~\ref{thm:tails}). We do
not redo these steps under (A1)--(A3). Instead, we compare $\rho$ with a log-concave majorant $\rho_*$ that agrees with
$\rho$ near $b$. The whole argument above applies to $\rho_*$ unchanged, and we show that the two Berezin measures at $(a,b)$
differ by an exponentially small amount in total variation. We write $R_{\alpha,\rho}$ and
$B_{\alpha,\rho}$ when the weight has to be named, and $T_u$ is the tangent line of $\ell$ at $u$
(Remark~\ref{rem:A123}).

\subsection{Comparison of Berezin measures}\label{ssec:comparison}
\WN{Lem.~\ref{WN-lem:comparison}}%
\begin{lemma}\label{lem:comparison}
Let $\rho\le\rho_*$ be positive continuous functions on $(0,\infty)$, let $\alpha>0$ and $p\in\Hn$, and suppose
that $D:=R_{\alpha,\rho}(p,p)$ and $D_*:=R_{\alpha,\rho_*}(p,p)$ are positive. Then $D\ge D_*$, and the densities
$w,w_*$ of the Berezin measures at $p$ for the two weights satisfy
\[
  \int_{\Hn}|w-w_*|\le2\sqrt\varepsilon+2\varepsilon,\qquad \varepsilon:=\frac{D-D_*}{D}.
\]
\end{lemma}

\begin{proof}
Put $K:=R_{\alpha,\rho}(\cdot,p)$ and $K_*:=R_{\alpha,\rho_*}(\cdot,p)$, and write $\|\cdot\|_\rho$ for the norm of
$L^2(\Hn,\rho^\alpha)$, similarly for $\rho_*$. Since $\rho\le\rho_*$, the harmonic function $K_*$ lies in the space
for $\rho^\alpha$, and the reproducing properties give $\langle K_*,K\rangle_\rho=K_*(p)=D_*$, $\|K\|_\rho^2=D$ and
$\|K_*\|_{\rho_*}^2=D_*$. Expanding the square,
\[
  \|K-K_*\|_\rho^2+\int_{\Hn}K_*^2\big(\rho_*^\alpha-\rho^\alpha\big)=D-D_* ,
\]
and both terms on the left are non-negative; in particular $D\ge D_*$. By Cauchy--Schwarz, and since
$\|K_*\|_\rho\le\|K_*\|_{\rho_*}\le\sqrt D$,
\[
  \int_{\Hn}\big|K^2-K_*^2\big|\rho^\alpha\le\|K-K_*\|_\rho\big(\|K\|_\rho+\|K_*\|_\rho\big)\le2\sqrt{D(D-D_*)} .
\]
Since $w=K^2\rho^\alpha/D$ and $w_*=K_*^2\rho_*^\alpha/D_*$, changing in turn the kernel, the weight and the
normalization gives
\[
  \int_{\Hn}|w-w_*|\le2\sqrt{\frac{D-D_*}{D}}+\frac{D-D_*}{D}+D_*\Big(\frac1{D_*}-\frac1D\Big)=2\sqrt\varepsilon+2\varepsilon.
  \qedhere
\]
\end{proof}

The lemma uses nothing about $\Hn$ or vertical weights; it holds for any two ordered weights on any domain, and, with
$|K|^2$ in place of $K^2$, also for spaces of holomorphic functions.

\subsection{Proof of Theorem B}\label{ssec:proofB}
\WN{Thm.~\ref{WN-thm:strict}}%
In terms of the tangent line $T_b$, hypotheses (A2) and (A3) say that
\begin{equation}\label{eq:A23}
  \ell(y)<T_b(y)\quad(y>0,\ y\ne b),\qquad \ell(0^+)<T_b(0),\qquad \limsup_{y\to\infty}\frac{\ell(y)}{y}<\ell'(b),
\end{equation}
since $T_b(y)-\ell(y)=\psi_b(b)-\psi_b(y)$, and $\rho=O(e^{\lambda y})$ for some $\lambda<\ell'(b)$ if and only if the
last inequality holds. Since $\ell$ is non-decreasing and $\ell''(b)<0$, also $\ell'(b)>0$.

\begin{proof}[Proof of Theorem~\ref{thm:B}]
\emph{Step 1: a log-concave majorant.} Choose an open interval $J\ni b$ with compact closure in $(0,\infty)$ on which
$\ell$ is smooth, $\ell'>0$ and $\ell''<0$. We claim that $T_u\ge\ell$ on $(0,\infty)$ for every $u$ close to $b$. On
$J$ this is concavity. Near $0$, choose $\epsilon>0$ with $\ell(\epsilon)<T_b(0)$, by \eqref{eq:A23}; for $u$
close to $b$ we have $T_u(0)>\ell(\epsilon)$, and then $\ell(y)\le\ell(\epsilon)<T_u(0)\le T_u(y)$ for
$0<y\le\epsilon$. At infinity, choose $\lambda$ with $\limsup_{y\to\infty}\ell(y)/y<\lambda<\ell'(b)$; for $u$ close to
$b$ the slopes $\ell'(u)$ exceed $\lambda$ by a fixed positive amount and the intercepts $T_u(0)$ are bounded, so
$T_u(y)\ge\lambda y\ge\ell(y)$ for all $y\ge Y_0$, with $Y_0$ independent of $u$. On the remaining compact set
$[\epsilon,Y_0]\setminus J$, the continuous function $T_b-\ell$ has a positive minimum by \eqref{eq:A23}, and
$T_u\to T_b$ uniformly there. This proves the claim. Now choose $b_-<b<b_+$ with $[b_-,b_+]\subset J$ and
$T_{b_\pm}\ge\ell$ on $(0,\infty)$, and put
\[
  \ell_*(y):=\begin{cases}
    T_{b_-}(y), & 0<y<b_-,\\
    \ell(y), & b_-\le y\le b_+,\\
    T_{b_+}(y), & y>b_+,
  \end{cases}
  \qquad \rho_*:=e^{\ell_*}.
\]
The derivative of $\ell_*$ is positive and non-increasing, also across the joins. So $\rho_*$ satisfies (H1),
and (H2) at $b$; moreover $\rho_*\ge\rho$, with equality on $[b_-,b_+]$.

\emph{Step 2: the diagonal kernels.} Put $D:=R_{\alpha,\rho}(b,b)$, $D_*:=R_{\alpha,\rho_*}(b,b)$,
\[
  I_\alpha(s):=\int_0^\infty e^{\alpha(\ell(y)-2sy)}\dd y=\rt_\alpha(\alpha s),\qquad
  I_{\alpha,*}(s):=\int_0^\infty e^{\alpha(\ell_*(y)-2sy)}\dd y ,
\]
so that $I_\alpha\le I_{\alpha,*}$ and, by \eqref{eq:diagonal},
$D=C_n\alpha^{n-1}\int_0^\infty s^{n-2}e^{-2\alpha bs}I_\alpha(s)^{-1}\dd s$, and similarly for $D_*$. Both are
positive, by (A3) and by (H1) for $\rho_*$. We show that $(D-D_*)/D_*=O(e^{-\eta\alpha})$ for some $\eta>0$.

\emph{Frequencies near $s_b$.} Choose $\tau>0$ with $\ell'(b_+)<2(s_b-\tau)<2(s_b+\tau)<\ell'(b_-)$. For
$|s-s_b|\le\tau$, the function $\ell_*(y)-2sy$ has its only maximum at the point $u_s\in(b_-,b_+)$ with
$\ell'(u_s)=2s$, and these points stay in a compact subinterval of $(b_-,b_+)$. Since $\ell\le\ell_*$ with
equality at $u_s$, $\ell(y)-2sy$ has the same maximum $\Lambda(s)=\ell(u_s)-2su_s$. By compactness, the values of
$\ell_*(y)-2sy$ at $b_\pm$ lie at least $c>0$ below $\Lambda(s)$, and the two exterior pieces are affine with slopes
bounded away from zero. Hence
\[
  0\le I_{\alpha,*}(s)-I_\alpha(s)\le\int_{(0,\infty)\setminus[b_-,b_+]}e^{\alpha(\ell_*(y)-2sy)}\dd y
  \le C\alpha^{-1}e^{\alpha(\Lambda(s)-c)},
\]
while Taylor's formula at $u_s$ gives $I_\alpha(s)\ge C_0\alpha^{-1/2}e^{\alpha\Lambda(s)}$, with $C_0>0$ independent of $s$.
Therefore
\[
  0\le\frac1{I_\alpha(s)}-\frac1{I_{\alpha,*}(s)}=\frac{I_{\alpha,*}(s)-I_\alpha(s)}{I_\alpha(s)\,I_{\alpha,*}(s)}
  \le\frac{Ce^{-c\alpha}}{I_{\alpha,*}(s)}\qquad(|s-s_b|\le\tau).
\]

\emph{Frequencies away from $s_b$.} Put $H_s(y):=\ell(y)-\ell(b)-2s(y-b)$. Since $H_{s_b\mp\tau}'(b)=\pm2\tau$, there
are closed intervals $J_+$ to the right of $b$ and $J_-$ to its left, of positive length, and $c_1>0$, such that
$H_{s_b-\tau}\ge c_1$ on $J_+$ and $H_{s_b+\tau}\ge c_1$ on $J_-$. For $s\le s_b-\tau$ the first bound persists on
$J_+$, since $H_s$ decreases in $s$ there; for $s\ge s_b+\tau$, on $J_-$, $H_s\ge c_1+2h(s-s_b-\tau)$ with
$h:=b-\max J_->0$. Restricting the integral $I_\alpha(s)$ to $J_\pm$ gives
\[
  \frac{e^{-2\alpha bs}}{I_\alpha(s)}\le Ce^{-\alpha(\ell(b)+c_1)}
  \begin{cases}
    1, & 0<s\le s_b-\tau,\\
    e^{-2\alpha h(s-s_b-\tau)}, & s\ge s_b+\tau,
  \end{cases}
\]
also where $I_\alpha(s)=\infty$, and the same bound holds for $I_{\alpha,*}\ge I_\alpha$. After multiplication by
$s^{n-2}$ and integration, these frequencies contribute at most $Ce^{-\alpha(\ell(b)+c_1)}$ to the integrals for
$D$ and $D_*$.

\emph{A lower bound for $D_*$.} By concavity, $\ell_*\le T_b=\ell(b)+2s_b(y-b)$, so for $s>s_b$
\[
  I_{\alpha,*}(s)\le\frac{e^{\alpha(\ell(b)-2s_bb)}}{2\alpha(s-s_b)},\qquad\text{hence}\qquad
  \frac{e^{-2\alpha bs}}{I_{\alpha,*}(s)}\ge2\alpha(s-s_b)\,e^{-\alpha\ell(b)}e^{-2\alpha b(s-s_b)} .
\]
On $[s_b+1/\alpha,\,s_b+2/\alpha]$ the right-hand side is at least $2e^{-4b}e^{-\alpha\ell(b)}$, and $s^{n-2}\ge s_b^{n-2}$, so
$D_*\ge2C_n\,s_b^{n-2}e^{-4b}\,\alpha^{n-2}e^{-\alpha\ell(b)}$.

Combining the three estimates, the frequencies near $s_b$ contribute at most $Ce^{-c\alpha}D_*$ to $D-D_*$, and
the others at most $C\alpha^{n-1}e^{-\alpha(\ell(b)+c_1)}\le C\alpha e^{-c_1\alpha}D_*$. Hence
$(D-D_*)/D_*=O(e^{-\eta\alpha})$ for every $\eta<\min(c,c_1)$.

\emph{Step 3: the Berezin measures.} The same holds at every point $(a,b)$, since the diagonal does not depend on $a$.
By Lemma~\ref{lem:comparison}, with $\varepsilon\le(D-D_*)/D_*$, for every bounded measurable $f$
\[
  \big|B_{\alpha,\rho}f(a,b)-B_{\alpha,\rho_*}f(a,b)\big|\le Ce^{-\eta\alpha/2}\,\|f\|_\infty .
\]

\emph{Step 4: transfer of the expansion.} Apply Theorem~\ref{thm:A} to $\rho_*$. Since $\ell_*=\ell$ near $b$, its
coefficients are
\[
  F_{jkm}\big(\ell_*'(b),\dots,\ell_*^{(M_j)}(b)\big)=F_{jkm}\big(\ell'(b),\dots,\ell^{(M_j)}(b)\big),
\]
and the error in Step~3 is $O(\alpha^{-N-1})$ for every $N$.
\end{proof}

\emph{Theorems C, D and E under the hypotheses of Theorem B.} Theorem~\ref{thm:C} concerns the operators $Q_1$,
$Q_2$, which are the same for $\rho$ and $\rho_*$. For Theorem~\ref{thm:D}, Step~2 gives
$R_{\alpha,\rho}(b,b)=R_{\alpha,\rho_*}(b,b){\big(1+O(e^{-\eta\alpha})\big)}$, and $\rho(b)=\rho_*(b)$; the expansion for
$\rho_*$, proved in Section~\ref{sec:diagonal}, has coefficients $d_j$ that depend only on the derivatives of
$\ell_*=\ell$ at $b$. For Theorem~\ref{thm:E}, the vanishing of $Q_jh(a,b)$ is a property of the coefficients, and
the second statement then follows from Theorem~\ref{thm:B}.

\begin{remark}\label{rem:HimpliesA}
\WN{Rem.~\ref{WN-rem:strictH}}%
Under (H1)--(H2), (A1) holds, and concavity gives $\ell\le T_b$; equality at another point $y$ would force
$\ell=T_b$ between $b$ and $y$, contradicting $\ell''(b)<0$. The same argument applies at $0$ when $\ell(0^+)$ is
finite, and $\ell(0^+)<T_b(0)$ is automatic when $\ell(0^+)=-\infty$; this gives (A2). For (A3), choose $u>b$ with
$\ell'(u)<\ell'(b)$; then $\ell\le T_u$ gives $\rho=O(e^{\ell'(u)y})$. So Theorem~\ref{thm:B} contains
Theorem~\ref{thm:A}, and what matters in global log-concavity is only that the tangent line at $b$ touches $\ell$
nowhere else, with separation at $0$ and at infinity.
\end{remark}

\subsection{An example}\label{ssec:1y2}
\WN{Ex.~\ref{WN-ex:strict1y2}; Sect.~\ref{WN-sec:ex-square}}%
\begin{example}\label{ex:1y2verify}
Let $\rho(y)=1+y^2$, so $\ell''(y)=2(1-y^2)/(1+y^2)^2$, and
\[
  T_u(0)=\ell(u)-u\,\ell'(u)=\log(1+u^2)-\frac{2u^2}{1+u^2}.
\]
As a function of $u$, $T_u(0)$ equals $\log2-1<0$ at $u=1$, has derivative $-u\,\ell''(u)>0$ for $u>1$, and tends to
$\infty$; so it has a unique zero $u_2\approx1.98029$ in $(1,\infty)$. Let $b>u_2$. Then (A1) holds,
$T_b(0)>0=\ell(0^+)$, and
$\ell(y)/y\to0<\ell'(b)$. Strict concavity of $\ell$ on $[1,\infty)$ gives $T_b>\ell$ there, except at $b$. On $[0,1]$,
$\ell$ is convex, so $T_b-\ell$ is concave there, and it is positive at both endpoints, hence on all of $[0,1]$. Thus
(A1)--(A3) hold, and Theorems~\ref{thm:B}--\ref{thm:D} apply at every $b>u_2$, as stated in
Example~\ref{ex:1y2}. At $b=u_2$ the tangent line passes through $(0,\ell(0^+))$, and (A2) fails.
\end{example}

\section{Dimension two}\label{sec:dim2}

In this section we prove Theorem~\ref{thm:E}. The proof computes the Berezin transform of the bounded harmonic
plane waves $e^{i\omega x-\omega y}$ almost exactly, using the action of $\Bharm$ on horizontal plane waves.

\subsection{Plane waves}\label{ssec:plane}
\WN{Prop.~\ref{WN-prop:plane}; Rem.~\ref{WN-rem:frequency}}%
\begin{proposition}\label{prop:plane}
Let $\omega\in\R^{n-1}$ and let $g$ be bounded and measurable on $(0,\infty)$. Then
\[
  \Bharm\big[e^{ix\cdot\omega}g(y)\big](a,b)=e^{ia\cdot\omega}\,\frac{N_\alpha[g](b;\omega)}{N_\alpha[1](b)},
\]
where
\[
  N_\alpha[g](b;\omega):=\frac{1}{|S^{n-2}|}\int_0^\infty g(y)\,\rho(y)^\alpha
  \int_{\R^{n-1}}\frac{e^{-(b+y)(|\xi|+|\xi+\omega|)}}{\rt_\alpha(|\xi|)\,\rt_\alpha(|\xi+\omega|)}\dd\xi\dd y ;
\]
in particular $N_\alpha[g](b;0)=N_\alpha[g](b)$.
\end{proposition}

\begin{proof}
Let $m_y(\xi):=e^{-(b+y)|\xi|}/\rt_\alpha(|\xi|)$, the Fourier transform of $z\mapsto R_\alpha(a+z,y;a,b)$
(Lemma~\ref{lem:Wstructure}). The Fourier transform of $z\mapsto e^{iz\cdot\omega}R_\alpha(a+z,y;a,b)$ is
$m_y(\cdot-\omega)$, and $m_y$ is real, so Parseval's identity gives
\[
  \int_{\R^{n-1}}e^{ix\cdot\omega}R_\alpha(x,y;a,b)^2\dd x
  =e^{ia\cdot\omega}(2\pi)^{1-n}\int_{\R^{n-1}}m_y(\xi)\,m_y(\xi+\omega)\dd\xi .
\]
Multiply by $g(y)\rho(y)^\alpha$, integrate in $y$, and divide by $R_\alpha(b,b)=C_nN_\alpha[1](b)$
(Proposition~\ref{prop:ratio}), where $C_n=(2\pi)^{1-n}|S^{n-2}|$.
\end{proof}

Since $\Bharm$ commutes with horizontal translations, it is diagonal in the horizontal frequency, and
Proposition~\ref{prop:plane} gives its action on each frequency. In $R_\alpha^2$, the horizontal integral against
$e^{ix\cdot\omega}$ pairs the mode $\xi$ with $\xi+\omega$, and what remains is a positive integrand.

\subsection{Proof of Theorem E}\label{ssec:proofE}
\WN{Thm.~\ref{WN-thm:harmonic2}}%
\begin{proof}[Proof of Theorem~\ref{thm:E}]
By Section~\ref{sec:beyond}, it suffices to consider the hypotheses of Theorem~\ref{thm:A}. Let $n=2$, fix
$\omega>0$, and let $h_\omega(x,y):=e^{i\omega x-\omega y}$, a bounded harmonic function. We apply
Proposition~\ref{prop:plane} with $g(y)=e^{-\omega y}$. Here $|S^0|=2$ and
$Z:=N_\alpha[1](b)=\int_0^\infty e^{-2br}\rt_\alpha(r)^{-1}\dd r$, so the frequency integral is normalized by $2Z$.

\emph{Outer frequencies.} For $\xi\ge0$, $|\xi|+|\xi+\omega|=2\xi+\omega$, and
\[
  \int_0^\infty\rho(y)^\alpha\,\frac{e^{-\omega y-(b+y)(2\xi+\omega)}}{\rt_\alpha(\xi)\,\rt_\alpha(\xi+\omega)}\dd y
  =e^{-b\omega}\,\frac{e^{-2b\xi}}{\rt_\alpha(\xi)} ,
\]
since the $y$-integral of $\rho^\alpha e^{-2(\xi+\omega)y}$ is $\rt_\alpha(\xi+\omega)$; where $\rt_\alpha(\xi)=\infty$ both
sides vanish. The range $\xi\le-\omega$ gives the same, by the substitution $\xi\mapsto-\xi-\omega$. So the two
outer ranges contribute $2e^{-b\omega}Z$, which after normalization and multiplication by $e^{ia\omega}$ is exactly
$h_\omega(a,b)$.

\emph{Middle frequencies.} For $-\omega<\xi<0$, both $|\xi|$ and $|\xi+\omega|$ lie in $(0,\omega)$. With $m_y$ as in the
proof of Proposition~\ref{prop:plane}, $\int_0^\infty\rho(y)^\alpha m_y(\xi)^2\dd y=e^{-2b|\xi|}/\rt_\alpha(|\xi|)$. By
Cauchy--Schwarz in $(\xi,y)$ and $e^{-\omega y}\le1$, the normalized contribution of this range is at most
\[
  \frac1{2Z}\int_0^\omega\frac{e^{-2br}}{\rt_\alpha(r)}\dd r=\frac12\,\mu_b\big(\{r<\omega\}\big)=O(e^{-\eta\alpha})
\]
in absolute value, by Lemma~\ref{lem:localize}(iii), since $\omega/\alpha<s_b-\tau$ for large $\alpha$.

Hence $\Bharm h_\omega(a,b)=h_\omega(a,b)+O(e^{-\eta\alpha})$. By Theorem~\ref{thm:A} and the uniqueness of
asymptotic expansions, $Q_jh_\omega(a,b)=0$ for every $j\ge1$.

\emph{General harmonic $h$.} If $h$ is harmonic near $(a,b)$ and $n=2$, then
$\Delta_x^k\partial_y^mh=(-1)^k\partial_y^{2k+m}h$. Hence $Q_jh(a,b)=P_j(\partial_y)h(a,b)$ for the polynomial
\[
  P_j(t):=\sum_{k,m}(-1)^k\,c_{jkm}(b)\,t^{2k+m}.
\]
Since $\partial_yh_\omega=-\omega h_\omega$, the previous step gives $P_j(-\omega)=0$ for every $\omega>0$, so $P_j\equiv0$
and $Q_jh(a,b)=0$. The second statement of Theorem~\ref{thm:E} now follows from Theorem~\ref{thm:A}.
\end{proof}

\begin{remark}\label{rem:dim2}
\WN{Rem.~\ref{WN-rem:harmonic2}(1),(2),(5)}\leavevmode
\begin{enumerate}
  \item[(a)] \emph{Coefficients.} $P_j\equiv0$ means $\sum_{2k+m=q}(-1)^kc_{jkm}=0$ for every $q$. For $j=1$ this is
        $c_{101}=0$ and $c_{110}=c_{102}$, as \eqref{eq:Q1} gives for $n=2$. For $j=2$ it is $c_{201}=0$,
        $c_{210}=c_{202}$, $c_{211}=c_{203}$ and $c_{204}-c_{212}+c_{220}=0$, which \eqref{eq:Q2} confirms for $n=2$,
        since then $c_{212}=2c_{204}$ and $c_{220}=c_{204}$. This is an independent check of Theorem~\ref{thm:C}.
  \item[(b)] \emph{Holomorphic and antiholomorphic parts.} For $n=2$ the plane wave $e^{i\xi x-|\xi|y}$ is $e^{i\xi z}$
        with $z=x+iy$, holomorphic, for $\xi>0$, and $e^{i\xi\bar z}$, antiholomorphic, for $\xi<0$. The outer
        frequencies in the proof are those where $\xi$ and $\xi+\omega$ have the same sign: they pair holomorphic
        with holomorphic and antiholomorphic with antiholomorphic modes, and they reproduce $h_\omega$ exactly.
        The middle frequencies form the cross term between the two halves of the kernel; they involve only
        frequencies below $\omega$, which is why their contribution is exponentially small.
  \item[(c)] \emph{Factorization.} The polynomial $\sum_{k,m}c_{jkm}X^kY^m$ vanishes on $X=-Y^2$, so it is divisible by
        $X+Y^2$. Hence, for $n=2$, $Q_j=S_j\Delta$ with $\Delta=\partial_x^2+\partial_y^2$ and $S_j$ a polynomial in
        $\partial_x^2$ and $\partial_y$ with coefficients frozen at $b$. For instance, $Q_1=-\ell_2^{-1}\Delta$ and
        $Q_2=\big(c_{202}+c_{203}\,\partial_y+c_{204}\,\Delta\big)\Delta$.
\end{enumerate}
\end{remark}

\begin{remark}[Relation to the holomorphic case]\label{rem:holo}
\WN{Sect.~\ref{WN-sec:holo}; Thm.~\ref{WN-thm:hol2}; Rem.~\ref{WN-rem:hol2}(3)}%
In polar coordinates $\xi=r\theta$, formula \eqref{eq:kernel} reads
\[
  R_\alpha(x,y;a,b)=2^{4-2n}\int_{S^{n-2}}K_\alpha\big((x-a)\cdot\theta+iy;\,ib\big)\dd\sigma(\theta),
\]
where $K_\alpha$ is the holomorphic Bergman kernel of the Siegel domain of Section~\ref{sec:intro}, with the weight
$\rho(\operatorname{Im}w-|z|^2)^\alpha$, at $z=0$ \cite[(6)]{Bradik2025}. For $n=2$ the sphere consists of the two points
$\pm1$, $K_\alpha$ is the kernel of the half-plane, and $R_\alpha=2\operatorname{Re}K_\alpha$. For $n\ge3$, projecting the
sphere onto the direction of $x-a$ gives the integral over $[-1,1]$ in \cite[(13)]{Bradik2025}. This is why the kernel is
stated in two forms in \cite[Thm.~1]{Bradik2025}, although the formula is the same.

For $n=2$, the Fourier multiplier of $K_\alpha$ is $\mathbf 1_{\{\xi>0\}}M_y$, and $M_y$ is even. The two Berezin densities
are not equal: at the point itself the harmonic one is twice the holomorphic one. But their local moments have the same
asymptotic series. Indeed, in the frequency split of Section~\ref{ssec:tails}, $M_y^{\rm high}$ vanishes near $\xi=0$. So
$\mathbf 1_{\{\xi>0\}}M_y^{\rm high}$ is smooth, and
\[
  \int_{\R}\big|\partial_\xi^k\big(\mathbf 1_{\{\xi>0\}}M_y^{\rm high}\big)\big|^2\dd\xi
  =\frac12\int_{\R}\big|\partial_\xi^kM_y^{\rm high}\big|^2\dd\xi\qquad(k\ge0).
\]
The squared norm of the low part and the value on the diagonal are halved as well, and $|K_\alpha|$ is even in $x-a$. Hence
the proofs of Theorem~\ref{thm:tails} and Theorem~\ref{thm:A} apply to $|K_\alpha|^2$, with the same series. So, under the
hypotheses of Theorem~\ref{thm:A}, the holomorphic Berezin transform on the half-plane has the same expansion, with the
same $Q_j$. By Lemma~\ref{lem:comparison} this also holds under those of Theorem~\ref{thm:B}, since the relative difference
of the diagonal values is the same. Since the holomorphic Berezin transform reproduces bounded holomorphic and
antiholomorphic functions, this explains Theorem~\ref{thm:E}.
\end{remark}

\section*{Declaration of generative AI and AI-assisted technologies in the manuscript preparation process}
During the preparation of this work the author used Claude (Anthropic) to carry out numerical experiments, which guided the
work, to develop and check proofs and computations, and to draft and revise text. After using this tool, the author reviewed
and edited the content as needed and takes full responsibility for the content of the publication.

\bibliographystyle{alpha}
\bibliography{bibliography}

\end{document}